\documentclass[11pt]{article}

\usepackage[T1]{fontenc}
\usepackage[utf8]{inputenc}
\usepackage{lmodern}
\usepackage{amsmath,amssymb,amsthm,mathtools}
\usepackage{geometry}
\usepackage{graphicx}
\usepackage{tikz}
\usepackage{enumitem}
\usepackage[hypertexnames=false, colorlinks=true, linkcolor=blue, citecolor=blue, urlcolor=blue]{hyperref}
\numberwithin{equation}{section}
\newtheorem{theorem}{Theorem}[section]
\newtheorem{lemma}[theorem]{Lemma}
\newtheorem{proposition}[theorem]{Proposition}
\newtheorem{corollary}[theorem]{Corollary}
\theoremstyle{definition}

\theoremstyle{remark}

\newtheorem*{remark*}{Remark}

\newcommand{\av}[1]{\langle #1\rangle_G}

\title{Calabi Functionals on Compact Manifolds of Vaisman Type\\[0.4em]
{\large Extremal metrics and Einstein--Weyl structures}}
\author{Chen Pan\thanks{School of Mathematics, Sichuan University, Chengdu, China.
E-mail: \texttt{2026322010031@stu.scu.edu.cn}.}
\and Li Sheng\thanks{Corresponding author. School of Mathematics, Sichuan University, Chengdu, China. E-mail: \texttt{lsheng@scu.edu.cn}.}}
\date{}

\hypersetup{
pdftitle={Calabi Functionals on Compact Manifolds of Vaisman Type},
pdfauthor={Chen Pan and Li Sheng},
pdfsubject={Extremal metrics and Einstein--Weyl structures},
pdfkeywords={locally conformally Kahler manifold, Vaisman metric, Einstein--Weyl structure, extremal metric, Calabi functional}
}
\begin{document}
\maketitle
\begin{abstract}
Let \(M\) be a compact connected complex manifold of Vaisman type
and complex dimension \(n\geq 2\). We answer both parts of Question~47.55
of Ornea and Verbitsky by constructing two nonlocal extensions of a Calabi-type
functional on unit-Lee Vaisman metrics. Among locally conformally
K\"ahler (LCK) metrics with potential in the preferred gauge, the
critical points of the first extension are precisely the Einstein--Weyl
Vaisman metrics. On the space of all LCK conformal classes, the critical
points of the second are precisely the Einstein--Weyl classes.
The construction relies on a unique normalization in each LCK conformal
class, depending smoothly on the metric, whose average is unit-Lee
Vaisman. In a fixed Lee class, the functional agrees with Calabi's
integral up to a positive factor and an additive constant. Under rescaling
of the Lee class, its derivative is an integral of squares, and
Einstein--Weyl metrics are stationary inflection points.
\end{abstract}
\vspace{0.4em}
\noindent\textbf{Key words and phrases.} locally conformally K\"ahler manifold, Vaisman metric, Einstein--Weyl structure, extremal metric, Calabi functional.
\par\vspace{0.3em}
\noindent\textbf{2020 Mathematics Subject Classification.} Primary 53C55. Secondary 53C25, 53C12.

\section{Introduction}
\label{sec:intro}

In a fixed K\"ahler class, Calabi \cite{Cal} characterized the critical
points of the integral of the squared scalar curvature by the
holomorphicity of the complex gradient of the scalar curvature.
On a compact complex manifold of Vaisman type, Ornea and Verbitsky
\cite[Question~47.55]{OVbook} ask whether an analogous variational
principle characterizes Einstein--Weyl Vaisman metrics and, separately,
Einstein--Weyl conformal classes. We answer both questions affirmatively.
The distinction matters even on a Hopf manifold. The example at the end
of Section~\ref{sec:main} gives a noncritical metric in the preferred
gauge whose conformal class is critical.

Let \((M,I)\) be a compact connected complex manifold of complex dimension
\(n\ge2\). A Hermitian metric \(g\) with fundamental form \(\omega\) is
\emph{locally conformally K\"ahler} (LCK) if
\[
 d\omega=\theta\wedge\omega,\qquad d\theta=0 .
\]
The real one-form \(\theta\) is the Lee form. Where \(\theta=df\), the form
\(e^{-f}\omega\) is K\"ahler. The metric is \emph{Vaisman} if
\(\nabla^g\theta=0\). Throughout, \(M\) is of \emph{Vaisman type}, that is,
it admits a Vaisman metric with \([\theta]\ne0\) in \(H^1(M,\mathbb R)\).
It follows that every LCK metric on \(M\) has nonzero Lee class
\cite[Remark~3.18 and Theorem~4.28]{OVbook}.

\noindent\emph{The two spaces.} In the first problem we vary \(\omega\) itself, subject to the existence on the
universal cover of a potential \(\varphi\) satisfying, for each deck transformation \(\gamma\),
\[
 \omega=\varphi^{-1}dd^c\varphi,\qquad \varphi>0,\qquad dd^c\varphi>0,\qquad
 \gamma^*\varphi=c_\gamma\varphi,\quad c_\gamma>0 .
\]
This is the preferred gauge.
In the second problem we vary \([\omega]=\{e^u\omega\mid u\in C^\infty(M,\mathbb R)\}\)
for arbitrary LCK forms \(\omega\), with no assumption on the existence of a
potential. Conformal change adds \(du\) to the Lee form and preserves its
cohomology class. The Lee class may vary in either problem.
Criticality means stationarity along every smooth two-sided path in the
given space. For paths of classes we use locally smooth families of representatives.

\noindent\emph{The choice of curvature integral.}
Rescale a Vaisman metric by a constant so that \(|\theta|_g=1\). We call
such a metric \emph{unit-Lee}. Its transverse K\"ahler form
\(\omega_0=d^c\theta\) has kernel spanned by \(\theta^\sharp\) and
\(I\theta^\sharp\). Let \(D\) be the Weyl connection and write
\(\rho^D(U,V)=\operatorname{Ric}(D)(IU,V)\). We denote the Chern scalar
curvature by \(s_g\), as in \cite{YZ}. By Section~\ref{sec:prelim},
\[
 s_g=\operatorname{tr}_{\omega_0}\operatorname{Ric}^T(\omega_0),\qquad
 \rho^D=\operatorname{Ric}^T(\omega_0)-\tfrac n2\omega_0,\qquad
 \operatorname{tr}_g\operatorname{Ric}(D)=2s_g-n(n-1).
\]
The Einstein--Weyl equation in our setting is \(\rho^D=0\).
Varying Calabi's integral in a fixed Lee class gives the transverse
extremal equation. This equation is unchanged by a constant rescaling
of \(\omega_0\), whereas
\(\operatorname{Ric}^T(b\omega_0)=\tfrac n2 b\omega_0\) can hold for
at most one \(b>0\). We therefore seek a curvature integral that retains
Calabi's first variation up to a constant factor in each Lee class and
detects the Einstein--Weyl equation when the Lee class varies.

For \(p>0\) put
\begin{equation}\label{eq:quad}
 \mathcal R_p(\omega)=\operatorname{Vol}(g)^{p/2-1}
 \int_M\left[\left(s_g-\frac{n(n-1)^2}{2(n+1)}\right)^2
       +\frac{(n-1)^2}{n+1}|\rho^D|_{\omega_0}^2\right]^{p/2}\,dV_g .
\end{equation}
For \(p>1\) the functional defined by the real trace alone is
\begin{equation}\label{eq:direct}
 \mathcal P_p(\omega)=\operatorname{Vol}(g)^{p/(n+1)-1}
 \int_M|\operatorname{tr}_g\operatorname{Ric}(D)|^p\,dV_g .
\end{equation}

\noindent\emph{Reduction to unit-Lee Vaisman metrics.}
Ornea and Verbitsky \cite[proof of Proposition~8.2]{OVlee} use averaging
to obtain a Vaisman metric in the Lee class of a given LCK metric.
For our variational problems we need this choice to depend smoothly
on the conformal class and to be independent of its representative.

Let \(G\) be the closure of the group generated by the Lee and anti-Lee
flows of a Vaisman metric. It depends only on \((M,I)\).
Write \(\av{\beta}=\int_G\tau^*\beta\,d\tau\) for the average with
respect to Haar probability measure. Since \(\av{\theta\wedge\omega}\)
need not equal \(\av{\theta}\wedge\av{\omega}\), we first make the Lee
form \(G\)-invariant. Lemma~\ref{lem:avg} gives in each LCK conformal
class a unique representative
\(\widehat\omega\) whose average \(\bar\omega=\av{\widehat\omega}\) satisfies
\[
 \theta_{\widehat\omega}=\theta_{\bar\omega}=\bar\theta,\qquad
 \nabla^{\bar g}\bar\theta=0,\qquad |\bar\theta|_{\bar g}=1.
\]
This normalization requires no potential. The average \(\bar\omega\)
has the same Lee class as \(\omega\) but need not lie in \([\omega]\).
In the preferred gauge, the lemma also normalizes the potential
\(\bar\varphi\) of \(\bar\omega\) uniquely so that
\[
 \widehat\omega=\frac{\varphi}{\bar\varphi}\omega,\qquad
 \av{\varphi/\bar\varphi}=1 .
\]
The ratio \(\varphi/\bar\varphi\) thus records the conformal factor
lost on passing from \(\omega\) to its class. We define
\begin{equation}\label{eq:preferred-functional}
 \mathcal R_p(\omega)=\mathcal R_p(\bar\omega)+
 \frac{1}{\operatorname{Vol}(\bar g)}
 \int_M\left(\frac{\varphi}{\bar\varphi}-1\right)^2\,dV_{\bar g}.
\end{equation}
For an arbitrary LCK class, comparison of the forms themselves gives
\begin{equation}\label{eq:class-functional}
 \mathcal R_p([\omega])=\mathcal R_p(\bar\omega)+
 \frac{1}{\operatorname{Vol}(\bar g)}
 \int_M|\widehat\omega-\bar\omega|_{\bar\omega}^2\,dV_{\bar g}.
\end{equation}
Formulas \eqref{eq:preferred-functional} and \eqref{eq:class-functional} also extend \(\mathcal P_p\) to these two spaces.
For a unit-Lee Vaisman metric,
\(\widehat\omega=\bar\omega=\omega\) and \(\varphi/\bar\varphi=1\).
Both added integrals then vanish.

Uniqueness in Lemma~\ref{lem:avg} allows us to vary each correction
term while keeping the average fixed. Indeed, the form
\((1-t)\bar\omega+t\widehat\omega\) has Lee form \(\bar\theta\) and
average \(\bar\omega\), so it is the normalized representative of its
class. In the preferred gauge the potentials have the same automorphy
character. Interpolating by \(\varphi_t=(1-t)\bar\varphi+t\varphi\)
gives the same representatives, since
\[
 \frac{\varphi_t}{\bar\varphi}\,\omega_t
   =\frac{dd^c\varphi_t}{\bar\varphi}
   =(1-t)\bar\omega+t\widehat\omega,\qquad
 \omega_t=\varphi_t^{-1}dd^c\varphi_t .
\]
Along either path the correction term is multiplied by \(t^2\). Stationarity at \(t=1\) forces
\(\varphi=\bar\varphi\) in the first problem and
\(\widehat\omega=\bar\omega\) in the second. At such a point, smooth
dependence in Lemma~\ref{lem:avg} ensures that the correction term has
zero first variation along every smooth path. Both problems therefore
reduce to variations of unit-Lee Vaisman metrics.

In what follows \(c_1(M)\) is taken in \(H^2(M,\mathbb R)\). In the statement below \(\bar\partial_B\) and \(\nabla^{1,0}\) refer to the transverse K\"ahler metric.

\begin{theorem}[Critical metrics and critical classes]\label{thm:main}
Let \((M,I)\) be a compact connected complex manifold of Vaisman type,
\(\dim_{\mathbb C}M=n\ge2\).
\begin{enumerate}[label=\textup{(\roman*)},nosep]
\item For \(p>0\), on the metrics in the preferred gauge and on the LCK conformal classes, respectively, we have
\[
 \begin{aligned}
 d\mathcal R_p(\omega)=0
 &\ \Longleftrightarrow\ \nabla^g\theta=0,\quad \operatorname{Ric}(D)=0,\\
 d\mathcal R_p([\omega])=0
 &\ \Longleftrightarrow\ [\omega]\text{ is Einstein--Weyl}.
 \end{aligned}
\]
\item If \(c_1(M)=0\), \(p>1\) and \(1/(p-1)\notin\{1,3,5,\ldots\}\), then in both spaces
\[
 d\mathcal P_p=0\quad\Longleftrightarrow\quad\mathcal P_p=0
 \quad\Longleftrightarrow\quad d\mathcal R_p=0 .
\]
\item Without any assumption on \(c_1(M)\), in the preferred gauge we have
\[
 d\mathcal P_2(\omega)=0\ \Longleftrightarrow\
 \nabla^g\theta=0,\quad \bar\partial_B\nabla^{1,0}s_g=0,\quad
 \int_M\operatorname{tr}_g\operatorname{Ric}(D)\,dV_g=0 .
\]
The critical classes are the classes of these metrics.
\end{enumerate}
All four functionals are invariant under biholomorphic pullback.
Along smooth paths \(\mathcal R_p\) is smooth, and \(\mathcal P_p\) is
\(C^1\) for \(p>1\) and \(C^2\) for \(p\ge2\).
\end{theorem}

\noindent\emph{The two variations of \(\mathcal R_2\).}
In a fixed Lee class, the transverse curvature identity in
Section~\ref{sec:prelim} gives
\begin{equation}\label{eq:cal}
 \frac{n+1}{n^2-n+2}\mathcal R_2(\omega)-\int_M s_g^2\,dV_g=\mathrm{constant}.
\end{equation}
Since \(\operatorname{Scal}_g=2s_g-(n-1)/2\) and both the volume and
\(\int_Ms_g\,dV_g\) are fixed by \eqref{eq:powers}, it follows that
\[
 \frac d{dt}\int_M\operatorname{Scal}_{g_t}^2\,dV_{g_t}
 =\frac{4(n+1)}{n^2-n+2}\frac d{dt}\mathcal R_2(\omega_t)
\]
along any path of unit-Lee Vaisman metrics in that class.

Now vary the Lee class along
\[
 \omega_b=b\omega_0+b^2\theta\wedge\theta^c,\qquad
 [\theta_b]=b[\theta],\qquad b>0 .
\]
At an Einstein--Weyl metric, Calabi's integral has strictly positive
derivative at \(b=1\). For \(\mathcal R_2\), the calculation in
\eqref{eq:radial} gives
\[
 \left.\frac d{db}\right|_{b=1}\mathcal R_2(\omega_b)
 =(n-1)\int_M\left[(\operatorname{tr}_{\omega_0}\rho^D)^2+
           \frac{(n-1)^2}{n+1}|\rho^D|_{\omega_0}^2\right]\,dV_g .
\]
Thus a single variation detects the full Weyl Ricci tensor.
Along this path \(\mathcal R_2\) is strictly increasing. If \(\rho^D=0\),
its derivative vanishes to order two at \(b=1\), giving a stationary
inflection point. Both extensions have infimum zero and neither attains it.

\noindent Requiring this identity pointwise for every transverse Ricci tensor
determines both coefficients in \eqref{eq:quad}. Indeed, replace the
constant subtracted from \(s_g\) by \(a\) and the coefficient of
\(|\rho^D|^2\) on both sides by \(c>0\). By \eqref{eq:power} and
\eqref{eq:density}, the integrand of \(\mathcal R_2(\omega_b)\)
relative to \(dV_g\) becomes
\[
 b^{n-1}\left[
 s_g^2+c|\operatorname{Ric}^T(\omega_0)|_{\omega_0}^2
 -(2a+nc)b s_g+\left(a^2+\frac{cn^2(n-1)}4\right)b^2\right].
\]
Comparison of the linear and constant terms in the derivative at \(b=1\) gives
\[
 2a=(n-1)^2-c,\qquad
 (n+1)\big(4a^2+cn^2(n-1)\big)=n^2(n-1)\big((n-1)^2+c(n-1)\big).
\]
Elimination of \(a\) gives \((c+n-1)((n+1)c-(n-1)^2)=0\), whence
\(c=(n-1)^2/(n+1)\) and \(a=n(n-1)^2/(2(n+1))\), as \(c>0\).

\noindent\emph{The trace functional.}
The exceptional exponent \(p=2\) in Theorem~\ref{thm:main}\textup{(ii)}
has a geometric consequence. On an elliptic bundle over \(\mathbb F_1\)
with \(c_1(M)=0\), the extremal metric of Calabi gives a critical point
of \(\mathcal P_2\) of value \(16\sqrt6\,\pi^{3/2}/11\).
The same manifold admits no Einstein--Weyl class
(Section~\ref{sec:extreme}). Hence, for every \(\varepsilon>0\),
\(\mathcal P_2+\varepsilon\mathcal P_3\) has no critical points on
either space, although it converges to \(\mathcal P_2\) in \(C^2\)
on every smooth family with compact parameter manifold
(Corollary~\ref{cor:mix}).

\noindent\emph{Related work.}
Ichiyama, Furuhata and Urakawa \cite{IFU} and Ichiyama \cite{Ich}
studied curvature functionals on the space of Weyl structures.
On compact oriented four-manifolds, closed Einstein--Weyl structures
minimize the total squared norm of the curvature of the Weyl connection
on \(TM\) \cite[Section~2]{PPS96}.
For scalar curvature integrals in a fixed K\"ahler class, see Maschler
\cite[Proposition~2.2]{Maschler}. In Sasaki geometry, Boyer, Galicki
and Simanca \cite[Propositions~3.2, 3.4 and Theorem~3.5]{BGS} computed
the first variation of the energy and gave a sufficient condition for
criticality. When the basic first Chern class is proportional to the
transverse K\"ahler class, Futaki, Ono and Wang
\cite[Proposition~4.13]{FOW} characterized transverse K\"ahler--Einstein
metrics as the critical points of a functional on Sasaki structures.

For compact complex manifolds of dimension at least three, Popovici
and Soheil \cite[Corollary~5.3, (36), and Propositions~5.4 and~6.2]{PS}
used constant rescalings to characterize LCK metrics as critical points
among Hermitian metrics. Angella, Calamai, Pediconi and Spotti \cite{ACPS}
varied the complex structure with the locally conformally symplectic
form fixed. Yang and Zhang \cite{YZ} considered conformal variations
of the Chern scalar curvature. In our second problem, a conformal
variation fixes the argument of \eqref{eq:class-functional}, while
\eqref{eq:power} changes the Lee class.

\noindent\emph{Further results.}
Sections~\ref{sec:prelim} and~\ref{sec:main} contain the normalization
and the proof of Theorem~\ref{thm:main}.
Given a transversely extremal metric with positive mean Chern scalar
curvature, Proposition~\ref{prop:extremal} shows that an Einstein--Weyl
class exists precisely when the transverse metric is K\"ahler--Einstein.
For the rescaling in the positive K\"ahler--Einstein case, see
\cite[Proposition~4.6]{SV}. Theorem~\ref{thm:extremal-spectrum}
gives a spectral characterization for an extremal transverse metric
when \(c_1(M)=0\) and the Weyl Ricci trace has mean zero. If the metric
fails to be Einstein--Weyl, an explicit test function gives a strict
upper bound for the corresponding Rayleigh quotient.

Section~\ref{sec:existence} concerns existence (see also
\cite[Remark~47.57]{OVbook}). Suppose \(c_1(M)=0\). Consider a sequence of unit-Lee Vaisman
metrics whose transverse forms are uniformly bounded above by a fixed
multiple of a reference transverse form. Theorem~\ref{thm:finiteexist}
shows that if the normalized \(L^1\) norm of the Weyl Ricci trace tends to
zero, a subsequence of the transverse forms converges strongly in
\(L^q\), \(1\le q<\infty\), to the transverse form of a smooth
Einstein--Weyl Vaisman metric. The proof uses the strict concavity
of the logarithmic determinant and requires no uniform lower bound on
the transverse forms. Theorem~\ref{thm:one-metric}
gives a sufficient condition in a fixed Lee class in terms of the
Ricci potential and a spectral hypothesis at a single Vaisman metric.

\newpage
\section{Preliminaries}
\label{sec:prelim}

\subsection{The preferred gauge}

For real tangent vectors \(U,V\), a real one-form \(\theta\) and a real function \(f\), we use the conventions of \cite[Chapters~4, 8, 12 and 41]{OVbook}, i.e.,
\[
 \omega(U,V)=g(IU,V),\quad \theta^c=-\theta\circ I,\quad
 d^cf=-df\circ I,\quad dd^cf=2\mathrm{i}\partial\bar\partial f,\quad
 dV_g=\frac{\omega^n}{n!}.
\]
We note that the Lee form depends smoothly on the metric. In fact, it is enough to solve \(d\omega\wedge\omega^{n-2}=\theta\wedge\omega^{n-1}\) for \(\theta\). That \(\theta\mapsto\theta\wedge\omega^{n-1}\) is an isomorphism follows at once from \(\iota_U\omega^n=n(\iota_U\omega)\wedge\omega^{n-1}\).

We shall use the same letters for forms and their pullbacks to the universal cover. Recall from \cite[Definition~12.10]{OVbook} that in the preferred gauge an LCK metric with potential is given by
\begin{equation}\label{eq:pref}
 \omega=\varphi^{-1}dd^c\varphi,\quad \varphi>0,\quad dd^c\varphi>0,\quad
 \gamma^*\varphi=c_\gamma\varphi,\quad c_\gamma>0
\end{equation}
for every deck transformation \(\gamma\). As \(c_\gamma\) occurs in both the numerator and the denominator of \(\varphi^{-1}dd^c\varphi\), the latter defines a form on \(M\). We have
\[
 \theta=-d\log\varphi,\qquad
 d^c\theta=-d\theta^c=dd^c\log\varphi=\omega-\theta\wedge\theta^c .
\]
In particular there is only the choice of a positive constant factor in \(\varphi\). If the metric is Vaisman, we know that \(d^c\theta=|\theta|_g^2\omega-\theta\wedge\theta^c\) \cite[Propositions~8.3 and~12.11]{OVbook}. Comparing the two expressions for \(d^c\theta\), we get \(|\theta|_g=1\). Conversely, if we start with a Vaisman metric with \(|\theta|_g=1\), then for \(df=\theta\) on the cover,
\[
 e^fdd^ce^{-f}=-dd^cf+df\wedge d^cf
              =d^c\theta+\theta\wedge\theta^c=\omega .
\]
Furthermore \(e^{-f}\) has the automorphy required in \eqref{eq:pref}, since \(f-\gamma^*f\) is constant.

For the Weyl connection we do not need the potential. In fact, for any LCK form \(\omega\), let \(df=\theta\) on the cover. The Levi-Civita connection of the K\"ahler metric \(\widetilde\omega=e^{-f}\omega\) is preserved by the deck transformations, which are homotheties of this metric. So it defines a connection \(D\) on \(M\), the same for all the metrics in \([\omega]\) as \(e^{-(f+u)}e^u\omega=e^{-f}\omega\).

Suppose that \(\operatorname{Ric}(D)=\lambda g\), i.e., the class is Einstein--Weyl. With the convention of \cite[Definition~41.2]{OVbook} we have \(\operatorname{tr}_g\operatorname{Ric}(D)=2n\operatorname{Scal}^D=2n\lambda\). As \(\rho^D\) is the Ricci form of \(\widetilde\omega\) on the cover, it is closed. Hence
\[
 0=d\rho^D\wedge\widetilde\omega^{n-2}
   =d(e^f\lambda)\wedge\widetilde\omega^{n-1}.
\]
The function \(e^f\lambda\) is constant. Since \([\theta]\ne0\), there is a deck
transformation \(\gamma\) with \(\gamma^*f-f\ne0\). For this \(\gamma\),
\[
 0=\gamma^*(e^f\lambda)-e^f\lambda
   =(e^{\gamma^*f-f}-1)e^f\lambda .
\]
The factor \(e^{\gamma^*f-f}-1\) is nonzero, so \(\lambda=0\).
The Einstein--Weyl condition reduces to \(\operatorname{Ric}(D)=0\).
The Gauduchon representative of such a class is Vaisman \cite{Gaud}
(see also \cite[Remark~41.3 and Corollary~41.5]{OVbook}). We normalize it by
\(|\theta|_g=1\).

\subsection{The normalized representative of a conformal class}

Fix a unit-Lee Vaisman form \(\omega^V\), and let \(X\) be its Lee field,
so that \(g^V(X,\cdot)=\theta^V\). The fields \(X\) and \(IX\) are
commuting holomorphic Killing fields. The closure \(G\) of the group
generated by their flows is a torus \cite[Lemma~8.4]{OVbook}.
Tsukada's proportionality theorem \cite[Corollary~2.7]{TsukadaMaps}
(see also \cite[Proposition~32.1]{OVbook} and \cite[Fact~2.5]{IstratiLCS})
shows that all Vaisman Lee fields are proportional by constant factors.
In particular \(G\) is independent of the reference metric.

For a general LCK form, averaging the equation \(d\omega=\theta\wedge\omega\)
gives \(d\av{\omega}=\av{\theta\wedge\omega}\).
To take the Lee form outside the average, we first choose a conformal
representative whose Lee form is invariant under \(G\).

\begin{lemma}[Normalization by averaging]\label{lem:avg}
Every LCK class contains a unique representative \(\widehat\omega\) such that
\(\bar\omega=\av{\widehat\omega}\) is unit-Lee Vaisman and
\(\theta_{\widehat\omega}=\theta_{\bar\omega}=\bar\theta\).
For \(\omega\) in this class, take \(df=\av{\theta}-\theta\) on \(M\). Then
\begin{equation}\label{eq:average}
 \widehat\omega=\frac{\av{\theta}(X)^2}{\av{e^f\omega}(X,IX)}e^f\omega,\qquad
 \bar\theta=\av{\theta}-d\log\big(\av{e^f\omega}(X,IX)\big).
\end{equation}
If \(\omega\) is given by \eqref{eq:pref}, the potential \(\bar\varphi\)
of \(\bar\omega\) has a unique scaling such that
\begin{equation}\label{eq:potratio}
 \widehat\omega=\frac{\varphi}{\bar\varphi}\omega,\qquad
 \frac{\varphi}{\bar\varphi}=\frac{e^f}{\av{e^f}},\qquad
 \left\langle\frac{\varphi}{\bar\varphi}\right\rangle_G=1 .
\end{equation}
The forms and the ratio depend smoothly on \(\omega\) in smooth families.
\end{lemma}

\begin{proof}
\emph{Part 1. An invariant Lee form.}
The connected group \(G\) acts trivially on cohomology. In particular
\(\av{\theta}-\theta\) is exact.
For the Lee classes, see \cite[proof of Theorem~5.1]{Tsukada} and
\cite[Fact~2.6]{IstratiLCS}. We follow the averaging argument in
\cite[proof of Proposition~8.2]{OVlee}.

If we take \(df=\av{\theta}-\theta\), then the Lee form of \(e^f\omega\) is already \(G\)-invariant. So we can average as in \cite[Proposition~29.1]{OVbook} and get
\[
 d(e^f\omega)=\av{\theta}\wedge e^f\omega,\qquad
 d\av{e^f\omega}=\av{\theta}\wedge\av{e^f\omega}.
\]
Applying Cartan's formula to \(\av{\theta}\) we see that both \(\av{\theta}(X)\) and \(\av{\theta}(IX)\) are constant. Now \(\av{\theta}\wedge\theta^V\wedge(\omega_0^V)^{n-1}\) is exact, as \(\omega_0^V=-d(\theta^V)^c\), and in this product we need only the component of \(\av{\theta}\) in the direction of \((\theta^V)^c\). Hence
\[
 0=\int_M\av{\theta}\wedge\theta^V\wedge(\omega_0^V)^{n-1}
 =-(n-1)!\av{\theta}(IX)\operatorname{Vol}(g^V).
\]

\emph{Part 2. The normalization.}
The average \(\av{e^f\omega}\) is positive because \(G\) acts by biholomorphisms.
Using Cartan's formula twice, with \([X,IX]=0\) and \(\av{\theta}(IX)=0\), we get
\begin{align*}
 d\iota_X\av{e^f\omega}
 &=-\av{\theta}(X)\av{e^f\omega}+\av{\theta}\wedge\iota_X\av{e^f\omega},\\
 d\big(\av{e^f\omega}(X,IX)\big)
 &=-\iota_{IX}d\iota_X\av{e^f\omega}\\
 &=\av{\theta}(X)\iota_{IX}\av{e^f\omega}
   +\av{e^f\omega}(X,IX)\av{\theta}.
\end{align*}
If \(\av{\theta}(X)=0\), then
\(\av{\theta}=d\log\big(\av{e^f\omega}(X,IX)\big)\), contradicting
\([\av{\theta}]=[\theta]\ne0\).

We can now normalize as in \cite[proof of Proposition~4.1]{IstratiTorus}.
Averaging \eqref{eq:average} and using the invariance of the denominator, we find
\[
 \bar\omega=\frac{\av{\theta}(X)^2\av{e^f\omega}}
                   {\av{e^f\omega}(X,IX)} .
\]
The two forms have the same Lee form, which we can now write as
\begin{align*}
 \theta_{\widehat\omega}=\theta_{\bar\omega}
 &=\av{\theta}-d\log\big(\av{e^f\omega}(X,IX)\big)\\
 &=-\frac{\av{\theta}(X)\iota_{IX}\av{e^f\omega}}
            {\av{e^f\omega}(X,IX)}=\bar\theta .
\end{align*}
Evaluating the formula for \(\bar\theta\) on \(X\), we get
\[
 \bar g(X,\cdot)=-\iota_{IX}\bar\omega=\av{\theta}(X)\bar\theta,\qquad
 \bar\theta(X)=\av{\theta}(X).
\]
We can now take \(X/\av{\theta}(X)\) as the unit Lee field of \(\bar g\). That it is parallel follows from \(2\nabla^{\bar g}\bar\theta=\av{\theta}(X)^{-1}\mathcal L_X\bar g+d\bar\theta=0\), as \(X\) is Killing and the Lee form is closed.

\emph{Part 3. Uniqueness.}
Assume that \(e^{u+f}\omega\) also satisfies the requirements. The invariance of its Lee form \(\av{\theta}+du\) follows from the fact that it is the Lee form of the average. Thus for each \(\tau\in G\) we have \(d(\tau^*u-u)=0\). As \(\tau^*u\) and \(u\) have the same maximum, \(\tau^*u=u\), and in particular \(Xu=0\). According to Tsukada's theorem the Lee field of the average is a constant multiple of \(X\). Since \((\av{\theta}+du)(X)=\av{\theta}(X)\) and the length of this field is one, the multiple is \(1/\av{\theta}(X)\). Consequently,
\[
 e^u\av{e^f\omega}(X,IX)=\av{e^{u+f}\omega}(X,IX)=\av{\theta}(X)^2 .
\]
This determines \(e^u\) and gives back \eqref{eq:average}.

\emph{Part 4. The ratio of the potentials.}
For \(\omega\) in the preferred gauge, the two Lee forms on the cover give
\[
 d\log\frac{\varphi}{\bar\varphi}
 =\bar\theta-\theta=df-d\log\big(\av{e^f\omega}(X,IX)\big).
\]
The right-hand side is exact on \(M\). Hence \(\varphi/\bar\varphi\) is a function on \(M\), or equivalently \(\varphi\) and \(\bar\varphi\) have the same character. We can thus choose the constant factor in \(\bar\varphi\), uniquely, so that \(\varphi/\bar\varphi\) is the factor in \eqref{eq:average}. If we write \(\varphi=(\varphi/\bar\varphi)\bar\varphi\) and use \(d\log\bar\varphi=-\bar\theta\) in taking \(dd^c\), we get
\begin{align*}
 \widehat\omega
 &=\bar\varphi^{-1}dd^c\varphi\\
 &=\frac{\varphi}{\bar\varphi}\bar\omega+dd^c\frac{\varphi}{\bar\varphi}
 -d\frac{\varphi}{\bar\varphi}\wedge\bar\theta^c
 -\bar\theta\wedge d^c\frac{\varphi}{\bar\varphi}.
\end{align*}
We note that \(X\) and \(IX\) annihilate \(\av{\varphi/\bar\varphi}\). Since \([X,IX]=0\) and the average commutes with \(d\) and \(d^c\), the three terms containing derivatives of the quotient make no contribution when we take the average and evaluate on \((X,IX)\). In other words,
\[
 \bar\theta(X)^2=\av{\widehat\omega}(X,IX)
 =\av{\varphi/\bar\varphi}\bar\theta(X)^2 .
\]
It follows that \(\av{\varphi/\bar\varphi}=1\), as \(\bar\theta(X)\ne0\). Applying this equality to the factor in \eqref{eq:average}, we get \eqref{eq:potratio}.

Finally, to choose \(f\) smoothly, prescribe \(f=0\) at a fixed point. In any coordinate ball integrate \(\av{\theta}-\theta\) first from this point to the center along a fixed path and then along the radii. This gives smooth dependence on the parameters and, by exactness, the same function on overlaps. Neither \eqref{eq:average} nor \eqref{eq:potratio} depends on the additive constant.
\end{proof}

\subsection{Transverse curvature and integration}
Recall that a form \(\beta\) is \emph{basic} if
\(\iota_X\beta=\iota_{IX}\beta=\mathcal{L}_X\beta=\mathcal{L}_{IX}\beta=0\).
For a function the condition reduces to \(Xu=(IX)u=0\).
Replacing \(X\) by a nonzero constant multiple does not change the basic forms.
If \(\omega\) is a unit-Lee Vaisman form, then
\[
 \omega_0=-d\theta^c=\omega-\theta\wedge\theta^c,\qquad
 \ker\omega_0=\operatorname{span}_{\mathbb R}\{X,IX\},\qquad d\omega_0=0.
\]
In fact, \(\omega_0(U,IU)=g(U,U)-\theta(U)^2-\theta^c(U)^2\), and
Cartan's formula gives the invariance of \(\omega_0\) under both flows.
Thus \(\omega_0\) is basic and induces the transverse K\"ahler metric \(g_0\).
We use the subscript \(B\) for differentiation of basic forms.

Choose local holomorphic coordinates \((w,z^1,\ldots,z^{n-1})\) on the cover with
\(\partial_w=(\theta^\sharp-\mathrm{i} I\theta^\sharp)/2\).
Then
\((\log\varphi)_w=-1/2\) and \(2(\log\varphi)_{i\bar j}=(g_0)_{i\bar j}\).
Eliminating the entries below the first diagonal entry, we get
\begin{align*}
 2\varphi_{w\bar w}&=\varphi/2,\qquad 2\varphi_{i\bar w}=-\varphi(\log\varphi)_i,\\
 2\varphi_{i\bar j}-\frac{(2\varphi_{i\bar w})(2\varphi_{w\bar j})}{2\varphi_{w\bar w}}
 &=2\varphi_{i\bar j}-2\varphi(\log\varphi)_i(\log\varphi)_{\bar j}=\varphi(g_0)_{i\bar j}.
\end{align*}
In particular, \(\det(2\varphi_{\alpha\bar\beta})=\tfrac12\varphi^n\det g_0\) and
\(\det g=\tfrac12\det g_0\).
The Weyl connection lifts to the Levi-Civita connection of \(dd^c\varphi\).
Applying \(-\mathrm{i}\partial\bar\partial\log\) to the first determinant gives
\begin{equation}\label{eq:cover}
 \rho^D=\operatorname{Ric}^T(\omega_0)-n\mathrm{i}\partial\bar\partial\log\varphi
       =\operatorname{Ric}^T(\omega_0)-\tfrac n2\omega_0 .
\end{equation}
See \cite[Lemma~4.4 and the formula following Definition~4.5]{Istrati}.
From the second determinant we obtain \(s_g=\operatorname{tr}_{\omega_0}\operatorname{Ric}^T(\omega_0)\).
In the real tensor each transverse eigenvalue occurs twice, as
\(\operatorname{Ric}(D)(U,U)=\rho^D(U,IU)=\operatorname{Ric}(D)(IU,IU)\).
The form \(\rho^D\) is basic, so
\begin{equation}\label{eq:real}
 |\operatorname{Ric}(D)|_g^2=2|\rho^D|_{\omega_0}^2,\qquad
 \operatorname{tr}_g\operatorname{Ric}(D)=2\operatorname{tr}_{\omega_0}\rho^D=2s_g-n(n-1).
\end{equation}
We can also compute the de Rham class of \(\rho^D\) directly. In fact, using \(\omega_0=-d\theta^c\) and the above expression for \(\det g\), we have
\[
 -\mathrm{i}\partial\bar\partial\log\det g=-\mathrm{i}\partial_B\bar\partial_B\log\det g_0
 =\operatorname{Ric}^T(\omega_0),\qquad
 [\rho^D]_{\mathrm{dR}}=[\operatorname{Ric}^T(\omega_0)]_{\mathrm{dR}}=2\pi c_1(M).
\]
In particular \(c_1(M)=0\) whenever \(M\) admits an Einstein--Weyl class.

Let \(\beta\) be a basic \((2n-3)\)-form. We have
\(\beta\wedge d(\theta^V)^c=-\beta\wedge\omega_0^V=0\) by the transverse degree.
Together with \(d\theta^V=0\), this gives, by Stokes' theorem,
\begin{equation}\label{eq:stokes}
 \int_M d\beta\wedge\theta^V\wedge(\theta^V)^c
 =\int_M d\big(\beta\wedge\theta^V\wedge(\theta^V)^c\big)=0 .
\end{equation}
For the average in Lemma~\ref{lem:avg}, \(\bar\theta(X)\) is constant and \(\bar\theta(IX)=0\).
The basic forms \(\bar\theta-\bar\theta(X)\theta^V\) and its \(I\)-transform both wedge to zero with
\(\bar\omega_0^{n-1}\). Expanding \(\bar\omega^n\), we get
\begin{equation}\label{eq:measure}
 \begin{aligned}
 \bar\omega_0-\bar\theta(X)\omega_0^V&=-d\big(\bar\theta^c-\bar\theta(X)(\theta^V)^c\big),\\
 dV_{\bar g}
 &=\frac{\bar\omega_0^{n-1}\wedge\bar\theta\wedge\bar\theta^c}{(n-1)!}
 =\frac{\bar\theta(X)^2}{(n-1)!}\bar\omega_0^{n-1}\wedge\theta^V\wedge(\theta^V)^c .
 \end{aligned}
\end{equation}
The difference in \eqref{eq:measure} has a basic primitive, as does
\[
 \operatorname{Ric}^T(\bar\omega_0)-\operatorname{Ric}^T(\omega_0^V)
 =-\tfrac12dd^c\log\frac{\bar\omega_0^{n-1}}{(\omega_0^V)^{n-1}}.
\]
In the integrals below, \eqref{eq:stokes} allows us to replace each
\(\bar\omega_0\) by \(\bar\theta(X)\omega_0^V\) and the transverse Ricci form
by \(\operatorname{Ric}^T(\omega_0^V)\). Indeed, the other factors in each
transverse product are closed and basic. We obtain
\begin{equation}\label{eq:powers}
\begin{aligned}
 \operatorname{Vol}(\bar g)
 &=\frac{\bar\theta(X)^2}{(n-1)!}\int_M\bar\omega_0^{n-1}\wedge\theta^V\wedge(\theta^V)^c
 =\bar\theta(X)^{n+1}\operatorname{Vol}(g^V),\\
 \int_Ms_{\bar g}\,dV_{\bar g}
 &=\frac{\bar\theta(X)^2}{(n-2)!}\int_M\operatorname{Ric}^T(\bar\omega_0)\wedge\bar\omega_0^{n-2}
       \wedge\theta^V\wedge(\theta^V)^c
 =\bar\theta(X)^n\int_M s_{g^V}\,dV_{g^V}.
\end{aligned}
\end{equation}
To see that \(\bar\theta(X)>0\), apply the same argument to the mixed integral
\[
 (n-1)!\operatorname{Vol}(g^V)\bar\theta(X)
 =\int_M\bar\omega_0\wedge(\omega_0^V)^{n-2}\wedge\theta^V\wedge(\theta^V)^c>0 .
\]
If \(\bar\theta-\theta^V=du\), then
\((\bar\theta(X)-1)\operatorname{Vol}(g^V)=\int_MXu\,dV_{g^V}=0\) since \(X\) is Killing.
In this case \(\bar\theta(X)=1\), so both integrals in \eqref{eq:powers} are fixed.

For \(n\ge3\), choose a transverse unitary frame diagonalizing \(\operatorname{Ric}^T(\omega_0)\). Then
\[
 \int_M(s_g^2-|\operatorname{Ric}^T(\omega_0)|_{\omega_0}^2)\,dV_g
 =\int_M\frac{\operatorname{Ric}^T(\omega_0)^2\wedge\omega_0^{n-3}\wedge\theta\wedge\theta^c}{(n-3)!}.
\]
It follows from \eqref{eq:stokes}--\eqref{eq:powers} that this integral remains the same if we fix the Lee class. For \(n=2\) this is clear, since the integrand on the left is zero. On the other hand, squaring \eqref{eq:cover} we get
\[
 |\rho^D|_{\omega_0}^2=|\operatorname{Ric}^T(\omega_0)|_{\omega_0}^2-ns_g+\tfrac{n^2(n-1)}4.
\]
Thus in the expansion of \eqref{eq:quad} we need only keep the coefficient of \(\int_Ms_g^2\,dV_g\), i.e.,
\[
 \mathcal R_2(\omega)
 =\left(1+\frac{(n-1)^2}{n+1}\right)\int_Ms_g^2\,dV_g+\text{constant},
\]
which proves \eqref{eq:cal}.

\subsection{Lee rescaling and variations with fixed Lee class}
\label{sec:Lee}
The variations in \eqref{eq:power} and \eqref{eq:basic-path} are special cases of the type~I and type~II deformations of Madani, Moroianu and Pilca \cite[Section~3]{MMP}, respectively.
Let \(\omega=\varphi^{-1}dd^c\varphi\) be a unit-Lee Vaisman form.
Replace \(\varphi\) by \(\varphi^b\), \(b>0\). Its character is
\(\gamma\mapsto c_\gamma^b\), and from \(\omega=\omega_0+\theta\wedge\theta^c\) we obtain
\begin{equation}\label{eq:power}
 \omega_b=\varphi^{-b}dd^c\varphi^b=b\omega_0+b^2\theta\wedge\theta^c,\qquad
 \theta_b=b\theta,\qquad dV_{g_b}=b^{n-1}b^2dV_g=b^{n+1}dV_g .
\end{equation}
The Lee flow preserves \(g_b\), as it preserves each of \(\omega_0,\theta,\theta^c\) and \(I\).
Now \(g_b(\theta^\sharp/b,\cdot)=b\theta\), so \(|b\theta|_{g_b}=1\) and
\(2\nabla^{g_b}(b\theta)=b^{-1}\mathcal{L}_{\theta^\sharp}g_b+b\,d\theta=0\).
For the transverse positive K\"ahler--Einstein case see \cite[Proposition~4.6]{SV}.
As the transverse Ricci form is unchanged by constant rescaling, \eqref{eq:cover} gives
\begin{equation}\label{eq:density}
 s_{g_b}=b^{-1}s_g,\qquad
 |\rho^{D_b}|^2_{b\omega_0}=b^{-2}\left|\operatorname{Ric}^T(\omega_0)-\tfrac{nb}2\omega_0\right|^2_{\omega_0}.
\end{equation}
Locally, for \(df=\theta\), we have \(\Delta_g f=0\), \(|df|_g^2=1\) and
\(e^{-f}\operatorname{Scal}_{e^{-f}g}=\operatorname{tr}_g\operatorname{Ric}(D)\).
The conformal change formula and \eqref{eq:real} give
\[
 \operatorname{Scal}_g=e^{-f}\operatorname{Scal}_{e^{-f}g}+\tfrac{(2n-1)(n-1)}2
 =2s_g-\tfrac{n-1}2 .
\]
It follows from \eqref{eq:cal} and \eqref{eq:powers} that
\(\frac{4(n+1)}{n^2-n+2}\mathcal{R}_2(\omega)-\int_M\operatorname{Scal}_g^2\,dV_g\)
is constant in each Lee class. Along \eqref{eq:power}, formula \eqref{eq:density} gives
\begin{align*}
 \int_M\operatorname{Scal}_{g_b}^2\,dV_{g_b}
 &=b^{n-1}\int_M\left(2s_g-\tfrac{n-1}2b\right)^2\,dV_g,\\
 \left.\frac d{db}\right|_1\int_M\operatorname{Scal}_{g_b}^2\,dV_{g_b}
 &=(n-1)\int_M\operatorname{Scal}_g(\operatorname{Scal}_g-1)\,dV_g .
\end{align*}
If \(\operatorname{Ric}(D)=0\), the derivative along \eqref{eq:power} is positive since \(\operatorname{Scal}_g=(2n-1)(n-1)/2>1\).

To keep the Lee class fixed, take a smooth real basic function \(u\)
and replace \(\varphi\) by \(\varphi e^{tu/2}\). The resulting form is
\begin{equation}\label{eq:basic-path}
 (\varphi e^{tu/2})^{-1}dd^c(\varphi e^{tu/2})
 =\omega_0+t\mathrm{i}\partial_B\bar\partial_Bu+
 (\theta-\tfrac t2du)\wedge(\theta^c-\tfrac t2d^cu).
\end{equation}
If \(\omega_0+t\mathrm{i}\partial_B\bar\partial_Bu>0\), the metric in \eqref{eq:basic-path} satisfies
\(g_t(\theta^\sharp,\cdot)=\theta-\tfrac t2du\), \(g_t(\theta^\sharp,\theta^\sharp)=1\)
and \(2\nabla^{g_t}(\theta-\tfrac t2du)=\mathcal{L}_{\theta^\sharp}g_t+d(\theta-\tfrac t2du)=0\).
Compactness ensures transverse positivity for small \(|t|\).
Both \(\theta^\sharp\) and \(I\theta^\sharp\) are unit Killing fields, so their integral curves are geodesics.
The Hessian of \(u\) has zero trace along the leaves, and hence
\[
 \Delta_g u=\operatorname{div}_g\nabla^g u=2\Delta_{\omega_0}u
 =2\operatorname{tr}_{\omega_0}(\mathrm{i}\partial_B\bar\partial_Bu).
\]

\begin{lemma}[Decomposition of the Weyl Ricci form]
\label{lem:chern}
Let \(\omega\) be unit-Lee Vaisman. If \(c_1(M)=0\), then for some real basic \(f\),
\begin{equation}\label{eq:potential}
 \rho^D=\frac{\omega_0}{(n-1)\operatorname{Vol}(g)}\int_M\operatorname{tr}_{\omega_0}\rho^D\,dV_g+
              \mathrm{i}\partial_B\bar\partial_B f .
\end{equation}
In particular, when \(c_1(M)=0\), the identity \(\operatorname{tr}_g\operatorname{Ric}(D)=0\) implies \(\operatorname{Ric}(D)=0\).
\end{lemma}
\begin{proof}
We solve the trace equation
\[
 \tfrac12\Delta_g f=\operatorname{tr}_{\omega_0}\rho^D-
 \frac{1}{\operatorname{Vol}(g)}\int_M\operatorname{tr}_{\omega_0}\rho^D\,dV_g .
\]
As the integral of the right-hand side is zero, we can take the unique solution \(f\)
of mean zero. Each \(\tau\in G\) preserves the equation and the volume form,
so uniqueness gives the invariance of \(f\), i.e., \(f\) is basic.
Using \(\operatorname{tr}_{\omega_0}\omega_0=n-1\) and
\(\Delta_{\omega_0}f=\tfrac12\Delta_g f\), we see that the difference of the two
sides of \eqref{eq:potential} is primitive. It is also exact, in view of
\([\rho^D]_{\mathrm{dR}}=0\), \(\omega_0=-d\theta^c\) and
\(\mathrm{i}\partial_B\bar\partial_B f=\tfrac12dd^cf\).
In transverse complex dimension one the trace already determines the form.
Thus the difference vanishes for \(n=2\). If \(n\ge3\), for any closed primitive
basic \((1,1)\)-form \(\beta\) we have
\[
 *_g\beta=-\frac{\beta\wedge\omega_0^{n-3}\wedge\theta\wedge\theta^c}{(n-3)!},
 \qquad d(*_g\beta)=-\frac{\beta\wedge\omega_0^{n-2}\wedge\theta}{(n-3)!}=0 .
\]
Here \(d(\theta\wedge\theta^c)=\theta\wedge\omega_0\) and
\(\beta\wedge\omega_0^{n-2}=0\) by primitivity.
An exact coclosed form vanishes, which proves \eqref{eq:potential}. If \(\operatorname{tr}_g\operatorname{Ric}(D)=0\), then
\(\Delta_g f=0\) by \eqref{eq:real}, so \(f=0\) and \(\rho^D=0\).
\end{proof}

\begin{lemma}[Comparison of unit-Lee Vaisman forms]\label{lem:split}
Let \(\omega\) and \(\bar\omega_t\) be unit-Lee Vaisman forms with Lee forms \(\theta\) and \(\bar\theta_t\), respectively. Let \(X=\theta^\sharp\).
Then \(\bar\theta_t(X)\) is a positive constant and there is a unique real basic function \(u_t\) with
\(\int_M u_t\,dV_g=0\) such that
\begin{equation}\label{eq:split}
 \bar\omega_{0,t}=\bar\theta_t(X)\omega_0+\mathrm{i}\partial_B\bar\partial_Bu_t,\qquad
 dV_{\bar g_t}=\bar\theta_t(X)^2\frac{\bar\omega_{0,t}^{n-1}}{\omega_0^{n-1}}\,dV_g .
\end{equation}
Along a smooth path \(\bar\omega_t\), \(u_t\) varies smoothly with \(t\). If the path passes through \(\omega\) at \(t=0\), then
\begin{align*}
 \dot{\bar\omega}_{0,0}
 &=\dot{\bar\theta}_0(X)\omega_0+\mathrm{i}\partial_B\bar\partial_B\dot u_0,\\
 \left.\frac d{dt}\right|_0\,dV_{\bar g_t}
 &=\big(2\dot{\bar\theta}_0(X)+\operatorname{tr}_{\omega_0}\dot{\bar\omega}_{0,0}\big)\,dV_g\\
 &=\big((n+1)\dot{\bar\theta}_0(X)+\Delta_{\omega_0}\dot u_0\big)\,dV_g .
\end{align*}
\end{lemma}
\begin{proof}
Taking \(\omega\) as the reference form in \eqref{eq:measure}, we obtain the volume formula in \eqref{eq:split}. The constant \(\bar\theta_t(X)\) is positive by the mixed integral following \eqref{eq:powers}.
Applying \eqref{eq:stokes} and \eqref{eq:measure}, we get
\[
 \int_M\operatorname{tr}_{\omega_0}(\bar\omega_{0,t}-\bar\theta_t(X)\omega_0)\,dV_g
 =-\int_M\frac{d\big((\bar\theta_t^c-\bar\theta_t(X)\theta^c)\wedge\omega_0^{n-2}\big)
       \wedge\theta\wedge\theta^c}{(n-2)!}=0 .
\]
Thus we can solve
\(\Delta_g u_t=2\operatorname{tr}_{\omega_0}(\bar\omega_{0,t}-\bar\theta_t(X)\omega_0)\)
uniquely with zero mean. The inverse of \(\Delta_g\) on functions of mean zero commutes with \(G\) and preserves smooth dependence on \(t\). Hence \(u_t\) is basic and varies smoothly along smooth paths.
The difference \(\bar\omega_{0,t}-\bar\theta_t(X)\omega_0-\mathrm{i}\partial_B\bar\partial_Bu_t\) is exact by \eqref{eq:measure} and primitive by the trace equation. It vanishes by the Hodge star calculation in the proof of Lemma~\ref{lem:chern}.
For a similar argument using the basic \(dd^c\)-lemma, see \cite[proof of Lemma~32.3]{OVbook}.

At \(t=0\) on a smooth path through \(\omega\), we have \(\bar\theta_0(X)=1\) and \(u_0=0\).
Differentiating \eqref{eq:split} at \(t=0\) gives the stated formulas, since
\[
 \left.\frac d{dt}\right|_0\frac{\bar\omega_{0,t}^{n-1}}{\omega_0^{n-1}}
 =\operatorname{tr}_{\omega_0}\dot{\bar\omega}_{0,0}
 =(n-1)\dot{\bar\theta}_0(X)+\Delta_{\omega_0}\dot u_0 .\qedhere
\]
\end{proof}

\subsection{Variation of the scalar curvature integral}
Let \(\nabla\) denote the transverse Levi-Civita connection. In transverse holomorphic coordinates,
\[
 \nabla^{1,0}u=(g_0)^{i\bar j}u_{\bar j}\partial_i,\qquad
 \Delta_{\omega_0}u=(g_0)^{i\bar j}u_{i\bar j}.
\]
The transverse metric is extremal if \(\bar\partial_B\nabla^{1,0}s_g=0\).

\begin{lemma}[Variation in a fixed Lee class]
\label{lem:variation}
Fix \(p>1\) and \(\lambda\in\mathbb R\). Among unit-Lee Vaisman metrics in a fixed Lee class,
\(g\) is critical for \(\int_M|s_g-\lambda|^p\,dV_g\) if and only if
\begin{equation}
\label{eq:power-gradient}
 \bar\partial_B\nabla^{1,0}\big(|s_g-\lambda|^{p-2}(s_g-\lambda)\big)=0
\end{equation}
in the sense of distributions. At such a metric the signed power, taken to be zero at \(s_g=\lambda\), is smooth.
If, in addition, \(\min_Ms_g<\lambda<\max_Ms_g\), then \(1/(p-1)\in\{1,3,5,\ldots\}\).
\end{lemma}

\begin{proof}
\emph{Part 1. First variation.}
In \eqref{eq:split} we have \(\bar\theta_t(X)=1\) if the Lee class is fixed. Thus it suffices to consider \eqref{eq:basic-path}. Given any smooth real basic \(u\), we can take \(|t|\) small enough on either side of zero. If we differentiate the inverse matrix and the determinant of \(g_{0,t}\), we get at zero
\begin{align*}
 \left.\frac d{dt}\right|_0(g_{0,t})^{i\bar l}
 &=-(g_0)^{i\bar j}u_{k\bar j}(g_0)^{k\bar l},\\
 \left.\frac d{dt}\right|_0 dV_{g_t}
 &=\left(\left.\frac d{dt}\right|_0\log\det g_{0,t}\right)dV_g
 =\Delta_{\omega_0}u\,dV_g,\\
 \left.\frac d{dt}\right|_0\operatorname{Ric}^T(\omega_{0,t})
 &=-\mathrm{i}\partial_B\bar\partial_B\Delta_{\omega_0}u,\\
 \left.\frac d{dt}\right|_0s_{g_t}
 &=-\Delta_{\omega_0}^2u-(g_0)^{i\bar j}(g_0)^{k\bar l}\operatorname{Ric}^T(\omega_0)_{i\bar l}u_{k\bar j}.
\end{align*}
Note that \(|s_g-\lambda|^p\) is of class \(C^1\) for \(p>1\). For the term coming from the volume form, \eqref{eq:stokes} gives
\[
 \int_M |s_g-\lambda|^p\Delta_{\omega_0}u\,dV_g
 =-p\int_M |s_g-\lambda|^{p-2}(s_g-\lambda)
 \operatorname{Re}\big((g_0)^{k\bar l}u_k\partial_{\bar l}s_g\big)\,dV_g .
\]
The closedness of the transverse Ricci form gives
\((g_0)^{i\bar j}\nabla_{\bar j}\operatorname{Ric}^T(\omega_0)_{i\bar l}=\partial_{\bar l}s_g\).
Combining the last integral with the Ricci term in the variation of the scalar curvature, we obtain
\begin{equation}
\label{eq:scalar-variation}
\begin{aligned}
 -\frac1p\left.\frac d{dt}\right|_0\int_M|s_{g_t}-\lambda|^p\,dV_{g_t}
 &=\int_M|s_g-\lambda|^{p-2}(s_g-\lambda)\bigg[\Delta_{\omega_0}^2u\\
 &\quad+\operatorname{Re}\big((g_0)^{i\bar j}(g_0)^{k\bar l}
 \nabla_{\bar j}(\operatorname{Ric}^T(\omega_0)_{i\bar l}u_k)\big)\bigg]dV_g .
\end{aligned}
\end{equation}

\emph{Part 2. Regularity at a critical metric.}
Observe that for \(1<p<2\) the signed power need not be differentiable on \(\{s_g=\lambda\}\). We therefore leave the differentiations on \(u\). To use elliptic regularity on \(M\), we first have \(\Delta_{\omega_0}^2=\tfrac14\Delta_g^2\) on basic functions. Also, in taking the divergence of a horizontal vector field, the two terms corresponding to \(X,IX\) vanish, since \(\nabla^g_X X=\nabla^g_{IX}IX=0\). In the remaining directions the real trace is twice the real part of the complex trace. Thus we can take as an extension of the operator in brackets in \eqref{eq:scalar-variation}
\[
 u\longmapsto\tfrac14\Delta_g^2u+\tfrac12\operatorname{div}_g
 \left(\big(\operatorname{Ric}^T(\omega_0)(\nabla^g u,I\,\cdot)\big)^{\sharp_g}\right).
\]
If \(u\in C^\infty(M,\mathbb R)\) is arbitrary, we can use \(\av{u}\) in \eqref{eq:scalar-variation}. The operator commutes with the action of \(G\), whereas the signed power and the volume form are \(G\)-invariant. So we get at a critical metric, on dropping the average under the integral,
\[
 0=\int_M|s_g-\lambda|^{p-2}(s_g-\lambda)
 \left[\tfrac14\Delta_g^2u+\tfrac12\operatorname{div}_g
 \left(\big(\operatorname{Ric}^T(\omega_0)(\nabla^gu,I\,\cdot)\big)^{\sharp_g}\right)\right]dV_g .
\]
Thus the signed power is a distributional solution of the adjoint equation on \(M\).
As the principal symbol of the adjoint is \(|\xi|_g^4/4\), we can infer from elliptic regularity that
\(|s_g-\lambda|^{p-2}(s_g-\lambda)\in C^\infty(M)\).

\emph{Part 3. The critical point equation.}
Let \(u,v\) be smooth real basic functions. We use the symmetries
\(\nabla_i u_k=\nabla_k u_i\) and \(\nabla_{\bar j}v_{\bar l}=\nabla_{\bar l}v_{\bar j}\).
For the covariant derivatives of \(\partial_B u\), the commutation formula gives
\begin{align*}
 (g_0)^{k\bar l}\nabla_{\bar l}\nabla_k u_i
 &=(g_0)^{k\bar l}\nabla_i\nabla_{\bar l}u_k
   +(g_0)^{k\bar l}[\nabla_{\bar l},\nabla_i]u_k\\
 &=\partial_i\Delta_{\omega_0}u+(g_0)^{k\bar l}\operatorname{Ric}^T(\omega_0)_{i\bar l}u_k .
\end{align*}
Integrating by parts twice, we obtain
\begin{align*}
 &\operatorname{Re}\int_M
 \langle\bar\partial_B\nabla^{1,0}v,\bar\partial_B\nabla^{1,0}u\rangle\,dV_g
 =\operatorname{Re}\int_M (g_0)^{i\bar j}(g_0)^{k\bar l}
     (\nabla_{\bar j}v_{\bar l})(\nabla_i u_k)\,dV_g\\
 &\quad =-\operatorname{Re}\int_M (g_0)^{i\bar j}(g_0)^{k\bar l}
       v_{\bar j}\nabla_{\bar l}\nabla_k u_i\,dV_g
 =\operatorname{Re}\int_M v(g_0)^{i\bar j}\nabla_{\bar j}
       \big(\partial_i\Delta_{\omega_0}u+(g_0)^{k\bar l}\operatorname{Ric}^T(\omega_0)_{i\bar l}u_k\big)\,dV_g .
\end{align*}
We can now write \eqref{eq:scalar-variation} in the form
\begin{align*}
 -\frac1p\left.\frac d{dt}\right|_0\int_M|s_{g_t}-\lambda|^p\,dV_{g_t}
 &=\operatorname{Re}\int_M\left\langle
 \bar\partial_B\nabla^{1,0}\big(|s_g-\lambda|^{p-2}(s_g-\lambda)\big),
 \bar\partial_B\nabla^{1,0}u\right\rangle dV_g .
\end{align*}
Here we use the distributional pairing on the right. Now, at a critical metric, Part~2 allows us to take \(u=|s_g-\lambda|^{p-2}(s_g-\lambda)\). This yields
\[
 0=\int_M\big|\bar\partial_B\nabla^{1,0}\big(|s_g-\lambda|^{p-2}(s_g-\lambda)\big)\big|^2dV_g ,
\]
which proves \eqref{eq:power-gradient}. If we assume \eqref{eq:power-gradient}, the components of the gradient are holomorphic in the sense of distributions, hence smooth, in every transverse ball. Lowering the index we get the smoothness of the \(\bar\partial_B\)-derivatives of the signed power. As it is real and basic this accounts for all the first derivatives, and the pairing is zero for any \(u\).

\emph{Part 4. A change of sign.}
Suppose \(\min_Ms_g<\lambda<\max_Ms_g\). In this case the holomorphic gradient in \eqref{eq:power-gradient} does not vanish identically. Its zero set has empty interior by the identity theorem, and the same is true of \(\{s_g=\lambda\}\) as the gradient vanishes in its interior. Hence the closures of \(\{s_g<\lambda\}\) and \(\{s_g>\lambda\}\) cover \(M\), so they meet. Take a transverse ball about a common point. In it we can pick a point of each sign of \(s_g-\lambda\) with gradient nonzero at both points. On the disc determined by the complex line through them, some component of the gradient is not identically zero. Thus the common zero set of the components is discrete and contains neither point. We can join the points in the complement of this set in the disc (see Figure~\ref{fig:sign-change}), so at some point of the path
\[
 s_g=\lambda,\qquad d\big(|s_g-\lambda|^{p-2}(s_g-\lambda)\big)\ne0 .
\]

\begin{figure}[!ht]
\centering
\begin{tikzpicture}[x=1cm,y=1cm,font=\small,line cap=round,line join=round]
  \colorlet{curve}{blue!48!black}
  \draw[black!58,line width=.5pt,fill=black!2] (0,0) ellipse (4.65 and 1.42);
  \foreach \x/\y in {-2.05/0,-1.16/-.75,1.16/.75,2.05/0}{
    \draw[black,line width=.85pt] (\x,\y) ++(-.072,-.072) -- ++(.144,.144)
                     (\x,\y) ++(-.072,.072) -- ++(.144,-.144);
  }
  \draw[curve,line width=1.05pt]
    (-3.44,0) .. controls (-2.48,0) and (-2.29,.77) .. (-1.57,.77)
    .. controls (-.97,.77) and (-.48,.28) .. (0,0)
    .. controls (.48,-.28) and (.97,-.77) .. (1.57,-.77)
    .. controls (2.29,-.77) and (2.48,0) .. (3.44,0);
  \fill[curve] (-3.44,0) circle (1.85pt) node[below=3pt,black] {\(s_g<\lambda\)};
  \fill[curve] (3.44,0) circle (1.85pt) node[above=3pt,black] {\(s_g>\lambda\)};
  \draw[black!65,line width=.4pt] (0,.10) -- (0,.63);
  \draw[curve,fill=white,line width=1pt] (0,0) circle (2.55pt);
  \node at (0,.89) {\(s_g=\lambda\)};
\end{tikzpicture}
\caption{In the disc cut out by the complex line, the path avoids the isolated zeros (crosses) of the holomorphic gradient in \eqref{eq:power-gradient}. The open circle marks a regular zero of the signed power \(\lvert s_g-\lambda\rvert^{p-2}(s_g-\lambda)\).}
\label{fig:sign-change}
\end{figure}
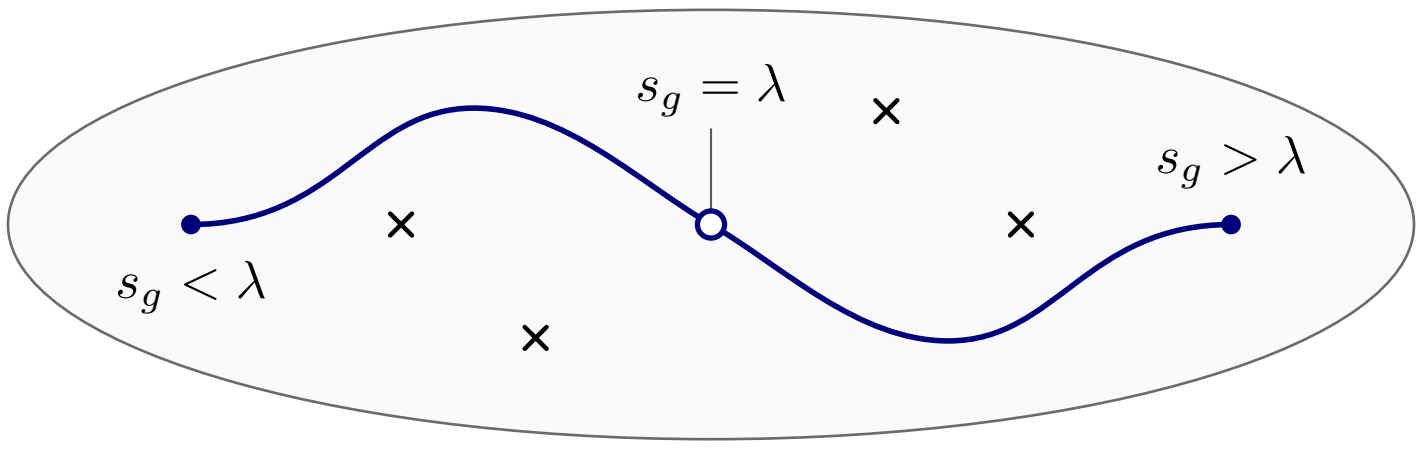
Take a transverse geodesic in the real gradient direction of the signed power at this point. Then
\begingroup
\medmuskip=1.7mu \thickmuskip=2.3mu \thinmuskip=1.55mu
\[
 |s_g-\lambda|^{p-2}(s_g-\lambda)=ct+O(t^2),\; c>0,\enspace
 s_g-\lambda=\operatorname{sgn}(t)c^{1/(p-1)}|t|^{1/(p-1)}(1+O(t)),\enspace
 \lim_{t\to0^\pm}\frac{s_g-\lambda}{|t|^{1/(p-1)}}=\pm c^{1/(p-1)} .
\]
\endgroup
These limits exclude vanishing to infinite order. Taylor's formula and the opposite signs give \(1/(p-1)\in\{1,3,5,\ldots\}\).
\end{proof}

\section{Proof of Theorem~\ref{thm:main}}
\label{sec:main}

\begin{proof}
\emph{Part 1. Variations with fixed average.}
For a unit-Lee Vaisman form, it follows from Tsukada's proportionality and Lemma~\ref{lem:avg} that
\(\av{\omega}=\widehat\omega=\bar\omega=\omega\).
Both constructions commute with biholomorphic pullback, since conjugation carries \(G\) to the corresponding group and preserves the Haar probability measure.

To see that the bracket in \eqref{eq:quad} is everywhere positive, we need only consider a point where \(\rho^D=0\).
At this point \(s_g-n(n-1)^2/(2(n+1))=n(n-1)/(n+1)>0\) by \eqref{eq:real}.
In view of Lemma~\ref{lem:avg}, the regularity assertions now follow by differentiation under the integral sign, observing that \(|\cdot|^p\in C^1\) for \(p>1\) and \(|\cdot|^p\in C^2\) for \(p\ge2\).

We take the following two paths, one in the space of metrics in the preferred gauge and the other in the space of LCK conformal classes.
\[
 \varphi_t=(1-t)\bar\varphi+t\varphi,\qquad
 \omega_t=\varphi_t^{-1}dd^c\varphi_t,\qquad
 [(1-t)\bar\omega+t\widehat\omega].
\]
The potentials have the same character by \eqref{eq:potratio}, and \(\bar\omega,\widehat\omega\) have Lee form \(\bar\theta\). We obtain
\[
 \begin{alignedat}{2}
  d\big((1-t)\bar\omega+t\widehat\omega\big)
 &=\bar\theta\wedge\big((1-t)\bar\omega+t\widehat\omega\big), &\qquad \av{(1-t)\bar\omega+t\widehat\omega}
 &=\bar\omega,\\
  \frac{\varphi_t}{\bar\varphi}\omega_t
 &=\frac{dd^c\varphi_t}{\bar\varphi}
 =(1-t)\bar\omega+t\widehat\omega, &\qquad \av{\varphi_t/\bar\varphi}
 &=1-t+t\av{\varphi/\bar\varphi}=1 .
 \end{alignedat}
\]
By convexity, \(\varphi_t/\bar\varphi\) and \((1-t)\bar\omega+t\widehat\omega\) are positive on \([0,1]\).
As \(M\) and its unit tangent bundle are compact, both remain positive on an open interval containing \([0,1]\).
In either case the latter form is the normalized representative by Lemma~\ref{lem:avg}, so its average remains \(\bar\omega\).
In \eqref{eq:preferred-functional} and \eqref{eq:class-functional} each difference is multiplied by \(t\), so each additional integral varies quadratically.
Differentiating at \(t=1\), we obtain
\begin{align*}
 \left.\frac d{dt}\right|_1\mathcal{R}_p(\omega_t)
 &=\frac{2}{\operatorname{Vol}(\bar g)}\int_M(\varphi/\bar\varphi-1)^2\,dV_{\bar g},\\
 \left.\frac d{dt}\right|_1\mathcal{R}_p([(1-t)\bar\omega+t\widehat\omega])
 &=\frac{2}{\operatorname{Vol}(\bar g)}\int_M|\widehat\omega-\bar\omega|_{\bar\omega}^2\,dV_{\bar g}.
\end{align*}
In the same way we get the two equalities for \(\mathcal{P}_p\). It follows that at a critical point \(\varphi=\bar\varphi\) in the first space and \(\widehat\omega=\bar\omega\) in the second. If now we take an arbitrary smooth path through such a point at \(t=0\), the additional term is \(O(t^2)\). Thus in taking the first variation we need only consider the average.

\emph{Part 2. The curvature functional.}
Along \eqref{eq:power}, the volume factor in \eqref{eq:quad} combines with the curvature scaling in \eqref{eq:density} to give
\[
 \mathcal{R}_p(\omega_b)=\operatorname{Vol}(g)^{p/2-1}\int_M
 \left\{b^{n-1}\left[\left(s_g-\frac{n(n-1)^2b}{2(n+1)}\right)^2+
 \frac{(n-1)^2}{n+1}\left|\operatorname{Ric}^T(\omega_0)-\frac{nb}2\omega_0\right|^2_{\omega_0}
 \right]\right\}^{p/2}\,dV_g .
\]
Using \(\langle\operatorname{Ric}^T(\omega_0),\omega_0\rangle_{\omega_0}=s_g\) and \(|\omega_0|^2_{\omega_0}=n-1\), we obtain
\begin{equation}
\label{eq:radial}
\begin{aligned}
 &\frac d{db}\left\{b^{n-1}\left[s_g^2+\frac{(n-1)^2}{n+1}|\operatorname{Ric}^T(\omega_0)|^2_{\omega_0}
       -\frac{2n(n-1)^2}{n+1}bs_g+\frac{n^3(n-1)^3}{2(n+1)^2}b^2\right]\right\}\\
 &=(n-1)b^{n-2}\left[s_g^2+\frac{(n-1)^2}{n+1}|\operatorname{Ric}^T(\omega_0)|^2_{\omega_0}
       -\frac{2n^2(n-1)}{n+1}bs_g+\frac{n^3(n-1)^2}{2(n+1)}b^2\right]\\
 &=(n-1)b^{n-2}\left[\left(s_g-\frac{n(n-1)b}2\right)^2+
 \frac{(n-1)^2}{n+1}\left|\operatorname{Ric}^T(\omega_0)-\frac{nb}2\omega_0\right|^2_{\omega_0}\right].
\end{aligned}
\end{equation}
In differentiating the \(p/2\)-th power at \(b=1\), the factor multiplying the sum of squares in \eqref{eq:radial} is strictly positive even for \(0<p<2\), as we have seen in Part~1. Hence by \eqref{eq:cover},
\[
 \left.\frac d{db}\right|_1\mathcal{R}_p(\omega_b)=0
 \quad\Longleftrightarrow\quad \operatorname{Ric}^T(\omega_0)=\tfrac n2\omega_0
 \quad\Longleftrightarrow\quad \operatorname{Ric}(D)=0 .
\]

Conversely, let \(\rho^D=0\), so that \(s_g=n(n-1)/2\).
With \(X=\theta^\sharp\), we differentiate \eqref{eq:powers} along an arbitrary smooth path of averages passing through \(\omega\) at \(t=0\).
Subtracting the variation of the volume form in the second equality, we get
\[
 \left.\frac d{dt}\right|_0\operatorname{Vol}(\bar g_t)=(n+1)\dot{\bar\theta}_0(X)\operatorname{Vol}(g),\qquad
 \int_M\left.\frac d{dt}\right|_0s_{\bar g_t}\,dV_g
 =-\frac{n(n-1)}2\dot{\bar\theta}_0(X)\operatorname{Vol}(g).
\]
As \(|\rho^D|_{\omega_0}^2\) has zero first variation at this metric, substitution in the first variation of \(\mathcal R_2\) gives
\begin{align*}
 \left.\frac d{dt}\right|_0\mathcal{R}_2(\bar\omega_t)
 &=\frac{2n(n-1)}{n+1}\int_M\left.\frac d{dt}\right|_0s_{\bar g_t}\,dV_g
 +\left(\frac{n(n-1)}{n+1}\right)^2\left.\frac d{dt}\right|_0\operatorname{Vol}(\bar g_t)=0 .
\end{align*}
Note that at \(t=0\) the quantity in brackets in \eqref{eq:quad} is the constant \((n(n-1)/(n+1))^2\). In differentiating for arbitrary \(p\) we get two terms from the variation of the volume, one with coefficient \(p/2-1\) from the factor outside the integral and the other with coefficient \(1\) from the integral itself. Thus
\[
 \left.\frac d{dt}\right|_0\mathcal{R}_p(\bar\omega_t)
 =\frac p2\left[\operatorname{Vol}(g)\left(\frac{n(n-1)}{n+1}\right)^2\right]^{p/2-1}
 \left.\frac d{dt}\right|_0\mathcal{R}_2(\bar\omega_t)=0 .
\]
In an Einstein--Weyl class the calculation applies to the unit-Lee Gauduchon representative. Together with Part~1 this proves \textup{(i)} in both spaces.

\emph{Part 3. The trace functional.}
Under constant rescaling \(g\mapsto bg\), the volume form acquires the factor \(b^n\), giving the volume exponent \(p/n-1\) in \cite[(1.1)]{YZ}.
In \eqref{eq:power}, \(dV_{g_b}=b^{n+1}dV_g\) and \(\operatorname{tr}_{g_b}\operatorname{Ric}(D_b)=b^{-1}(2s_g-n(n-1)b)\).
The powers of \(b\) cancel in \eqref{eq:direct}, giving
\begin{equation}
\label{eq:pradial}
 \mathcal{P}_p(\omega_b)
 =\operatorname{Vol}(g)^{p/(n+1)-1}\int_M|2s_g-n(n-1)b|^p\,dV_g ,
\end{equation}
and
\[
 \left.\frac d{db}\right|_1\mathcal{P}_p(\omega_b)
 =-pn(n-1)\operatorname{Vol}(g)^{p/(n+1)-1}
 \int_M|\operatorname{tr}_g\operatorname{Ric}(D)|^{p-2}\operatorname{tr}_g\operatorname{Ric}(D)\,dV_g .
\]
We use the continuous extension at zero for all signed powers.
Suppose that we have a critical metric and the trace does not vanish identically. Then it must take both signs. If the Lee class is fixed, according to \eqref{eq:powers} we need only vary \(\int_M|s_g-n(n-1)/2|^p\,dV_g\), since the factor relating it to \(\mathcal P_p\) is constant. In case \textup{(ii)} this contradicts Lemma~\ref{lem:variation}. The trace thus vanishes and Lemma~\ref{lem:chern} gives \(\operatorname{Ric}(D)=0\). Conversely, at such a metric both the metric and class functionals take their least value zero.

For \(p=2\), at a critical point \eqref{eq:pradial} and \eqref{eq:power-gradient} give
\[
 \int_M\operatorname{tr}_g\operatorname{Ric}(D)\,dV_g=0,\qquad \bar\partial_B\nabla^{1,0}s_g=0 .
\]
If we assume these equalities, then for a variation of the average we can apply \eqref{eq:split} and write the transverse variation as \(\dot{\bar\theta}_0(X)\omega_0+\mathrm{i}\partial_B\bar\partial_B\dot u_0\). For the two summands we use \eqref{eq:pradial} and \eqref{eq:scalar-variation}, respectively. It follows that
\begin{align*}
 \operatorname{Vol}(g)^{1-2/(n+1)}\left.\frac d{dt}\right|_0\mathcal{P}_2(\bar\omega_t)
 &=-2n(n-1)\dot{\bar\theta}_0(X)\int_M\operatorname{tr}_g\operatorname{Ric}(D)\,dV_g\\
 &\quad-8\operatorname{Re}\int_M\langle\bar\partial_B\nabla^{1,0}s_g,
 \bar\partial_B\nabla^{1,0}\dot u_0\rangle\,dV_g=0 .
\end{align*}
This proves \textup{(iii)} in view of Part~1.
\end{proof}

By \eqref{eq:radial}, \(\frac d{db}\mathcal R_p(\omega_b)\ge0\), with equality only if
\(\operatorname{Ric}^T(\omega_0)=nb\omega_0/2\), hence for at most one \(b\).
Thus \(\mathcal R_p(\omega_b)\) increases strictly and is \(O(b^{(n-1)p/2})\) as \(b\downarrow0\). Both extensions of \(\mathcal R_p\) have infimum zero. By Part~1 neither attains it.
If \(\rho^D=0\), the bracket in \eqref{eq:quad} is spatially constant for each \(b\), so
\(\mathcal{R}_p(\omega_b)=\mathcal{R}_2(\omega_b)^{p/2}\). Equations \eqref{eq:radial} and \eqref{eq:pradial} give
\begin{align*}
 \frac d{db}\mathcal{R}_p(\omega_b)
 &=\frac p2\mathcal{R}_2(\omega_b)^{p/2-1}
 \frac{n^3(n-1)^3}{2(n+1)}\operatorname{Vol}(g)b^{n-2}(1-b)^2,\\
 \mathcal{P}_p(\omega_b)&=\operatorname{Vol}(g)^{p/(n+1)}|n(n-1)(1-b)|^p .
\end{align*}
Hence \(b=1\) is a stationary inflection point for \(\mathcal R_p\).

For \(c_1(M)\ne0\) and \(p>1\), we can also use \eqref{eq:power} to compute
\[
 \operatorname{Vol}(g_b)^{p/(n+1)-1}\int_M(1+|s_{g_b}|^p)\,dV_{g_b}
 =b^p\operatorname{Vol}(g)^{p/(n+1)}+\operatorname{Vol}(g)^{p/(n+1)-1}\int_M|s_g|^p\,dV_g .
\]
The derivative at \(b=1\) is \(p\operatorname{Vol}(g)^{p/(n+1)}>0\). Neither extension of this functional
has critical points, in accord with \([\rho^D]_{\mathrm{dR}}=2\pi c_1(M)\ne0\).

\begin{corollary}[A sum of consecutive powers]
\label{cor:mix}
If \(c_1(M)=0\), \(p>1\) and \(\varepsilon>0\), the critical points of
\(\mathcal{P}_p+\varepsilon\mathcal{P}_{p+1}\) in the two spaces are precisely the
Einstein--Weyl Vaisman metrics and the Einstein--Weyl classes, respectively.
For \(p=2\) the convergence to \(\mathcal{P}_2\) as \(\varepsilon\downarrow0\)
is \(C^2\) on every smooth family with compact parameter manifold.
\end{corollary}
\begin{proof}
As the coefficient of the added integral is \(1+\varepsilon>0\), the same argument as in Theorem~\ref{thm:main} reduces the proof in either space to the unit-Lee Vaisman case. At a critical metric, if we differentiate the two terms as in \eqref{eq:pradial} and cancel the common nonzero factor, we get
\[
 0=\int_M|\operatorname{tr}_g\operatorname{Ric}(D)|^{p-2}\operatorname{tr}_g\operatorname{Ric}(D)
 \left(p+\varepsilon(p+1)\operatorname{Vol}(g)^{1/(n+1)}|\operatorname{tr}_g\operatorname{Ric}(D)|\right)dV_g .
\]
On the other hand, in the variation within the Lee class we get from \eqref{eq:real} and \eqref{eq:scalar-variation} the pairing of this very integrand with the fourth-order operator on the variation of the potential, multiplied by \(-2\operatorname{Vol}(g)^{p/(n+1)-1}\). As in Lemma~\ref{lem:variation} we can infer that the integrand is smooth by elliptic regularity. We may therefore take it for the variation of the potential, which gives
\[
 \bar\partial_B\nabla^{1,0}\!\left[
 |\operatorname{tr}_g\operatorname{Ric}(D)|^{p-2}\operatorname{tr}_g\operatorname{Ric}(D)
 \left(p+\varepsilon(p+1)\operatorname{Vol}(g)^{1/(n+1)}|\operatorname{tr}_g\operatorname{Ric}(D)|\right)\right]=0 .
\]

Suppose \(\operatorname{tr}_g\operatorname{Ric}(D)\not\equiv0\). The factor in parentheses is positive,
so the integral identity forces a change of sign. As in the proof of
Lemma~\ref{lem:variation}, the expression in brackets has a regular zero.
Along a transverse geodesic in the real gradient direction at this zero,
the expression in brackets is \(ct+O(t^2)\), \(c>0\). As the factor in
parentheses tends to \(p\), we have
\[
 \lim_{t\to0^\pm}\frac{\operatorname{tr}_g\operatorname{Ric}(D)}{|t|^{1/(p-1)}}
 =\pm(c/p)^{1/(p-1)} .
\]
Thus \(1/(p-1)\in\{1,3,5,\ldots\}\) by Taylor's formula. If we take this odd power of the smooth expression in brackets and subtract \(p^{1/(p-1)}\operatorname{tr}_g\operatorname{Ric}(D)\), then expansion of the second factor at \(p\) gives
\begin{align*}
 &\operatorname{tr}_g\operatorname{Ric}(D)\left[\left(p+\varepsilon(p+1)\operatorname{Vol}(g)^{1/(n+1)}|\operatorname{tr}_g\operatorname{Ric}(D)|\right)^{1/(p-1)}-p^{1/(p-1)}\right]\\
 &\quad=\frac{\varepsilon(p+1)p^{1/(p-1)-1}}{p-1}\operatorname{Vol}(g)^{1/(n+1)}
       \operatorname{tr}_g\operatorname{Ric}(D)|\operatorname{tr}_g\operatorname{Ric}(D)|+O(|\operatorname{tr}_g\operatorname{Ric}(D)|^3).
\end{align*}
Now divide both sides by \(t^{2/(p-1)}\). On the left, the two one-sided limits agree by smoothness, as the order of vanishing is at least \(2/(p-1)\). On the right, we have just seen that the two limits must be nonzero and opposite. This contradiction gives the vanishing of the trace, hence \(\operatorname{Ric}(D)=0\) by Lemma~\ref{lem:chern}. The converse is clear since we have a minimum of value zero in both spaces. For \(p=2\) the assertion on convergence follows from \(|\cdot|^3\in C^2\) and compactness of the parameter manifold.
\end{proof}

For a unit-Lee Vaisman metric, expanding the square in \eqref{eq:direct} for \(p=2\) gives
\[
 \frac{\operatorname{Vol}(g)^{1-2/(n+1)}}4\mathcal{P}_2(\omega)
 =\int_M s_g^2\,dV_g-n(n-1)\int_M s_g\,dV_g+\frac{n^2(n-1)^2}4\operatorname{Vol}(g).
\]
In the same Lee class the last two terms do not vary by \eqref{eq:powers}.

\paragraph{Example. A critical class with a noncritical preferred metric.}
The following Hopf metric has a flat Weyl connection but a Lee form of
nonconstant length.
On the universal cover of \((\mathbb C^n\setminus\{0\})/\langle z\mapsto e^{-\pi}z\rangle\) we take
\(\varphi_\varepsilon=|z|^2+\varepsilon\operatorname{Re}(z_1^2)\), where \(\varepsilon\in\mathbb R\) and \(0<|\varepsilon|<1\).
This is a special case of \cite[Example~12.15]{OVbook}. Put \(\omega_\varepsilon=\varphi_\varepsilon^{-1}dd^c\varphi_\varepsilon\).
We have \(\varphi_\varepsilon(e^{-\pi}z)=e^{-2\pi}\varphi_\varepsilon(z)\), and the potential is positive.
The K\"ahler metric on the covering is flat by the pluriharmonicity of \(\operatorname{Re}(z_1^2)\).
As \(\varphi_\varepsilon/|z|^2\) is unchanged under positive real dilations, it suffices in \eqref{eq:potratio} to take the average over the circle. Thus
\[
 \bar\varphi=\frac1{2\pi}\int_0^{2\pi}\varphi_\varepsilon(e^{\mathrm{i}t}z)\,dt=|z|^2,\qquad
 \omega_\varepsilon=\frac{|z|^2}{\varphi_\varepsilon}\bar\omega .
\]
With our choice of \(dd^c\), the form \(dd^c|z|^2\) induces four times the Euclidean metric. Thus
\[
 |\theta_\varepsilon|^2_{g_\varepsilon}
 =\frac{|d\varphi_\varepsilon|^2_{\mathrm{Eucl}}}{4\varphi_\varepsilon},\qquad
 |\theta_\varepsilon|^2_{g_\varepsilon}(e_1)=1+\varepsilon,\qquad
 |\theta_\varepsilon|^2_{g_\varepsilon}(\mathrm{i}e_1)=1-\varepsilon .
\]
The Lee form has nonconstant length. In particular, \(\omega_\varepsilon\) is not Vaisman.
We have \(\mathcal P_p([\omega_\varepsilon])=\mathcal P_p([\bar\omega])=0\).
For the metric itself we obtain from \eqref{eq:preferred-functional}
\[
 \left.\frac d{dt}\right|_1\mathcal{P}_p(\omega_{t\varepsilon})
 =2\mathcal{P}_p(\omega_\varepsilon)
 =\frac{2\varepsilon^2}{\operatorname{Vol}(\bar g)}
 \int_M\frac{(\operatorname{Re}(z_1^2))^2}{|z|^4}\,dV_{\bar g}>0 .
\]

\section{Extremal Metrics and Spectral Estimates}
\label{sec:spectral}

\subsection{Conformal and transverse extremality}
\begin{corollary}[Two criteria for an Einstein--Weyl class]
\label{cor:extremal}
The following conditions are equivalent.
\begin{enumerate}[label=\textup{(\roman*)},nosep]
\item \(M\) admits an Einstein--Weyl LCK class.
\item \(c_1(M)=0\) and, for some \(p>1\) with \(1/(p-1)\notin\{1,3,5,\ldots\}\),
\(\int_M|s_g-\operatorname{Vol}(g)^{-1}\int_Ms_g\,dV_g|^p\,dV_g\) is stationary in a fixed Lee class of unit-Lee Vaisman forms at a form with \(\int_Ms_g\,dV_g>0\).
\item \(c_1(M)=0\) and some unit-Lee Vaisman form with \(\int_Ms_g\,dV_g>0\) is \(n\)-conformally extremal in the sense of \cite{YZ}.
\end{enumerate}
In \textup{(ii)} and \textup{(iii)} the form \(\omega_b\) is Einstein--Weyl for
\begin{equation}\label{eq:scale-solution}
 b=\frac{2\int_Ms_g\,dV_g}{n(n-1)\operatorname{Vol}(g)} .
\end{equation}
\end{corollary}
\begin{proof}
In \textup{(ii)} the mean of \(s_g\) is fixed by \eqref{eq:powers}.
If \(s_g\) is nonconstant, it takes values on both sides of its mean,
contrary to Lemma~\ref{lem:variation}.

In \textup{(iii)} put \(\Box_gu=\operatorname{tr}_\omega(\mathrm{i}\partial\bar\partial u)\) as in \cite{YZ}.
From \(\log\det(e^{tu}g)=ntu+\log\det g\) and \(dV_{e^{tu}g}=e^{ntu}dV_g\) we get
\[
 s_{e^{tu}g}=e^{-tu}(s_g-nt\Box_gu),\qquad
 C_n(e^{tu}\omega)=\int_M|s_g-nt\Box_gu|^n\,dV_g .
\]
In particular, we can take \(u=s_g\). As \(s_g\) is basic, we can replace \(\Box_gs_g\) by \(\Delta_{\omega_0}s_g\) and integrate by parts to get
\begin{align*}
 0=\left.\frac d{dt}\right|_0 C_n(e^{ts_g}\omega)
 &=-n^2\int_M|s_g|^{n-2}s_g\Delta_{\omega_0}s_g\,dV_g\\
 &=n^2(n-1)\int_M|s_g|^{n-2}|\bar\partial_Bs_g|_{\omega_0}^2\,dV_g .
\end{align*}
It follows that \(ds_g=0\) wherever \(s_g\ne0\). The same equality holds in the interior of \(\{s_g=0\}\) and hence on \(M\) by continuity. Thus in both cases \(s_g\) is constant and the integral assumption gives its positivity. If we take \(b=2s_g/(n(n-1))\) as in \eqref{eq:scale-solution}, then \(\operatorname{tr}_{g_b}\operatorname{Ric}(D_b)=2s_g/b-n(n-1)=0\), so that \(\operatorname{Ric}(D_b)=0\) according to Lemma~\ref{lem:chern}.

Conversely, under \textup{(i)}, the unit-Lee Gauduchon representative is Vaisman
and satisfies \(\rho^D=0\). In particular, \(2\pi c_1(M)=[\rho^D]_{\mathrm{dR}}=0\)
and \(s_g=n(n-1)/2\).
The integral in \textup{(ii)} vanishes. For any real smooth \(u\),
\[
 \left.\frac d{dt}\right|_0 C_n(e^{tu}\omega)
 =-n^2s_g^{n-1}\int_M\Box_gu\,dV_g
 =-n^2s_g^{n-1}\int_Mu\,\frac{\mathrm{i}\partial\bar\partial\omega^{n-1}}{(n-1)!}=0
\]
by the Gauduchon condition. This proves \textup{(iii)} (see also \cite[Theorem~1.4(1) and Corollary~1.7]{YZ}).
\end{proof}

Suppose now that \(c_1(M)=0\), \(\int_Ms_g\,dV_g>0\) and \(\omega_0\) is extremal.
The choice of \(b\) in \eqref{eq:scale-solution} makes the mean of
\(\operatorname{tr}_{b\omega_0}\rho^{D_b}=b^{-1}s_g-n(n-1)/2\) equal to zero.
With respect to \(b\omega_0\) the gradient of this trace is
\(b^{-2}\nabla^{1,0}s_g\), transversely holomorphic by extremality.
Now in \eqref{eq:basic-path}, starting from \(\omega_b\), we take \(u=(\operatorname{tr}_{b\omega_0}\rho^{D_b})^3\) and denote the resulting forms by \(\omega_{b,t}\). In differentiating the gradient of the cube, the term containing the derivative of the holomorphic gradient in the barred directions drops out. Thus
\[
 \bar\partial_B\nabla^{1,0}_{b\omega_0}u
 =6(\operatorname{tr}_{b\omega_0}\rho^{D_b})\bar\partial_B\operatorname{tr}_{b\omega_0}\rho^{D_b}
 \otimes\nabla^{1,0}_{b\omega_0}\operatorname{tr}_{b\omega_0}\rho^{D_b}.
\]
In fact, the reason for taking the third power is that this same function occurs in the first variation for \(p=4\). By \eqref{eq:real}, \eqref{eq:scalar-variation} and the integration by parts in Lemma~\ref{lem:variation}, we have
\begin{align*}
 \left.\frac d{dt}\right|_0\mathcal{P}_4(\omega_{b,t})
 &=-64\operatorname{Vol}(g_b)^{4/(n+1)-1}
 \int_M|\bar\partial_B\nabla^{1,0}_{b\omega_0}u|_{b\omega_0}^2\,dV_{g_b}\\
 &=-2304\operatorname{Vol}(g_b)^{4/(n+1)-1}
 \int_M(\operatorname{tr}_{b\omega_0}\rho^{D_b})^2
 |\bar\partial_B\operatorname{tr}_{b\omega_0}\rho^{D_b}|_{b\omega_0}^4\,dV_{g_b}.
\end{align*}
Unless \(s_g\) is constant, on some open set both the trace and its differential are nonzero. Hence the last derivative is strictly negative in this case.

\subsection{Einstein--Weyl classes and extremal metrics}\label{sec:extreme}
For a fixed transversely holomorphic Reeb foliation, uniqueness of the transverse Sasaki-extremal metric, up to a foliated automorphism and a positive homothety, was proved by van Coevering \cite[Corollary~6]{vC}. In the following proposition we do not fix the Lee class.
\begin{proposition}[The transverse extremal case]
\label{prop:extremal}
Let \(\omega\) be unit-Lee Vaisman with \(\omega_0\) extremal and \(\int_Ms_g\,dV_g>0\). For \(b\) in \eqref{eq:scale-solution}, \(M\) admits an Einstein--Weyl LCK class if and only if \(\operatorname{Ric}(D_b)=0\). In this case every critical value of \(\mathcal{P}_p\), \(p>1\), on either space is zero.
\end{proposition}
\begin{proof}
Assume that there exists an Einstein--Weyl class and take for \(\bar\omega\) its Gauduchon representative with \(|\bar\theta|_{\bar g}=1\). Then \(c_1(M)=0\) and \(s_{\bar g}=n(n-1)/2\). If we use any unit-Lee Vaisman form \(\omega\) as reference and put \(X=\theta^\sharp\), then on dividing the two equalities in \eqref{eq:powers} we obtain
\[
 \frac{n(n-1)}2=\frac{\int_M s_{\bar g}\,dV_{\bar g}}{\operatorname{Vol}(\bar g)}
 =\frac{\int_Ms_g\,dV_g}{\bar\theta(X)\operatorname{Vol}(g)} ,
\]
which determines \(\bar\theta(X)=b>0\) as in \eqref{eq:scale-solution}. Hence we may apply \eqref{eq:split} and \eqref{eq:potential} to write
\[
 \bar\omega_0=b\omega_0+\mathrm{i}\partial_B\bar\partial_Bu,\qquad
 \operatorname{Ric}^T(\omega_0)=\tfrac{nb}2\omega_0+\mathrm{i}\partial_B\bar\partial_B f .
\]
The potentials \(\varphi^b e^{tu/2}\), \(0\le t\le1\), join the two transverse forms along the segment
\[
 \omega_{0,t}=b\omega_0+t\mathrm{i}\partial_B\bar\partial_Bu
 =(1-t)b\omega_0+t\bar\omega_0>0 .
\]
The transverse Ricci potential satisfies
\[
 f_t=f-\log\frac{\omega_{0,t}^{n-1}}{(b\omega_0)^{n-1}}-\tfrac n2tu,\qquad
 \mathrm{i}\partial_B\bar\partial_B f_t
 =\operatorname{Ric}^T(\omega_{0,t})-\tfrac n2\omega_{0,t}.
\]
At \(t=1\) only the transverse equality \(\omega_{0,1}=\bar\omega_0\)
is needed. From the second identity and \eqref{eq:cover} we obtain
\[
 \mathrm{i}\partial_B\bar\partial_B f_1
 =\operatorname{Ric}^T(\bar\omega_0)-\tfrac n2\bar\omega_0=0 .
\]
Taking the trace gives \(\Delta_{\bar\omega_0}f_1=0\).
By compactness, \(f_1\) is constant.

For the transverse Futaki pairing we refer to \cite[Theorem~4.9 and (25)]{FOW}.
Proposition~5.2 of \cite{BGS} treats canonical Sasakian representatives. Corollary~5.3(3) of \cite{BGS} further assumes that the basic first Chern class is a positive multiple of the transverse K\"ahler class.
Futaki, Hattori and Ornea \cite{FHO} use the top power of the Chern--Ricci form.
Their invariant vanishes on compact Vaisman manifolds \cite[Theorem~41.12]{OVbook} and, more generally, on compact LCK manifolds with potential \cite{Perri}.

Fix a real basic \(v\) with \(\bar\partial_B\nabla^{1,0}v=0\).
The gradient is taken with respect to \(g_0\) throughout.
In transverse coordinates, \(\partial_{\bar j}((g_0)^{i\bar k}v_{\bar k})=0\).
The divergence calculation also uses the equation for \(f_t\).
\begin{align*}
 \partial_{\bar j}\big(bv+t(\nabla^{1,0}v)u\big)
 &=bv_{\bar j}+tu_{i\bar j}(g_0)^{i\bar k}v_{\bar k}
 =(g_{0,t})_{i\bar j}(g_0)^{i\bar k}v_{\bar k},\\
 \operatorname{div}_{\omega_{0,t}}(\nabla^{1,0}v)
 &=\partial_i\big((g_0)^{i\bar k}v_{\bar k}\big)
   +(g_0)^{i\bar k}v_{\bar k}\,\partial_i\log\det g_{0,t},\\
 \partial_{\bar j}\operatorname{div}_{\omega_{0,t}}(\nabla^{1,0}v)
 &=-\operatorname{Ric}^T(\omega_{0,t})_{i\bar j}(g_0)^{i\bar k}v_{\bar k}\\
 &=-\big((f_t)_{i\bar j}+\tfrac n2(g_{0,t})_{i\bar j}\big)(g_0)^{i\bar k}v_{\bar k}\\
 &=-\partial_{\bar j}\big((\nabla^{1,0}v)f_t
       +\tfrac n2(bv+t(\nabla^{1,0}v)u)\big).
\end{align*}
The bracketed function below is basic and holomorphic, hence constant.
By \eqref{eq:stokes},
\[
 \int_M\Big[\operatorname{div}_{\omega_{0,t}}(\nabla^{1,0}v)
  +(\nabla^{1,0}v)f_t+\tfrac n2\big(bv+t(\nabla^{1,0}v)u\big)\Big]
  \Delta_{\omega_{0,t}}u\,dV_{g_t}=0 .
\]
Differentiating \(f_t\) and the volume formula in \eqref{eq:split}, we find
\[
 \dot f_t=-\Delta_{\omega_{0,t}}u-\tfrac n2u,\qquad
 \partial_t dV_{g_t}=(\Delta_{\omega_{0,t}}u)dV_{g_t}.
\]
Apply \eqref{eq:stokes} first to the divergence and then to the Laplacian.
\begin{align*}
 &\frac d{dt}\int_M(\nabla^{1,0}v)f_t\,dV_{g_t}\\
 &=\int_M\Big[-(\nabla^{1,0}v)\Delta_{\omega_{0,t}}u-\tfrac n2(\nabla^{1,0}v)u
       +\big((\nabla^{1,0}v)f_t\big)\Delta_{\omega_{0,t}}u\Big]dV_{g_t}\\
 &=\int_M\Big[\big(\operatorname{div}_{\omega_{0,t}}(\nabla^{1,0}v)
       +(\nabla^{1,0}v)f_t\big)\Delta_{\omega_{0,t}}u
       -\tfrac n2(\nabla^{1,0}v)u\Big]dV_{g_t}\\
 &=-\tfrac n2\int_M\Big[\big(bv+t(\nabla^{1,0}v)u\big)\Delta_{\omega_{0,t}}u
       +(\nabla^{1,0}v)u\Big]dV_{g_t}\\
 &=-\tfrac n2\int_M\Big[-(g_{0,t})^{r\bar j}u_r
       \partial_{\bar j}\big(bv+t(\nabla^{1,0}v)u\big)
       +(\nabla^{1,0}v)u\Big]dV_{g_t}=0 .
\end{align*}
The last two terms cancel because
\((g_{0,t})^{r\bar j}u_r(g_{0,t})_{i\bar j}(g_0)^{i\bar k}v_{\bar k}
=(\nabla^{1,0}v)u\).
At the endpoints we have \(df_1=0\), \(f_0=f\) and \(dV_{g_b}=b^{n+1}dV_g\).
Consequently,
\[
 0=\int_M(\nabla^{1,0}v)f_1\,dV_{g_1}
   =b^{n+1}\int_M(\nabla^{1,0}v)f\,dV_g .
\]
By \eqref{eq:stokes} and the equation for \(f\),
\begin{equation}\label{eq:pair}
 0=\int_M(\nabla^{1,0}v)f\,dV_g=-\int_Mv\Delta_{\omega_0}f\,dV_g
 =-\int_Mv(s_g-n(n-1)b/2)\,dV_g .
\end{equation}
If \(\omega_0\) is extremal, take \(v=s_g-n(n-1)b/2\) in \eqref{eq:pair}.
\[
 \int_M\left(s_g-\tfrac{n(n-1)b}2\right)^2dV_g=0,
 \qquad s_g=\tfrac{n(n-1)b}2 .
\]
The trace equation now reads \(\Delta_{\omega_0}f=s_g-n(n-1)b/2=0\).
Integrating by parts as in \eqref{eq:stokes}, we get
\[
 \int_M|\bar\partial_B f|_{\omega_0}^2\,dV_g
 =-\int_M f\Delta_{\omega_0}f\,dV_g=0 .
\]
It follows that \(df=0\) and
\(\operatorname{Ric}^T(b\omega_0)=\operatorname{Ric}^T(\omega_0)=nb\omega_0/2\).
Thus \(\operatorname{Ric}(D_b)=0\) by \eqref{eq:cover}.
Conversely, \([\omega_b]\) is then an Einstein--Weyl class.

If an Einstein--Weyl class exists, \eqref{eq:pair} holds for every unit-Lee
Vaisman form with its own \(b\). Part~1 of the proof of Theorem~\ref{thm:main}
reduces both critical point problems for \(\mathcal P_p\) to such forms.
At a critical point, set
\[
 v=|\operatorname{tr}_g\operatorname{Ric}(D)|^{p-2}
       \operatorname{tr}_g\operatorname{Ric}(D).
\]
As in Part~3, variations in a fixed Lee class and \eqref{eq:power-gradient}
show that \(v\) is smooth and \(\bar\partial_B\nabla^{1,0}v=0\).
Stationarity at \(b=1\) in \eqref{eq:pradial} means that
\[
 0=-pn(n-1)\operatorname{Vol}(g)^{p/(n+1)-1}\int_Mv\,dV_g .
\]
Since \(\int_Mv\,dV_g=0\), the constant \(n(n-1)b/2\) in \eqref{eq:pair}
can be replaced by \(n(n-1)/2\). The identity becomes
\[
 0=\int_Mv\left(s_g-\tfrac{n(n-1)}2\right)dV_g
 =\tfrac12\int_M|\operatorname{tr}_g\operatorname{Ric}(D)|^p\,dV_g .
\]
This proves the assertion about the critical values of \(\mathcal P_p\).
\end{proof}

\paragraph{A positive critical value of \(\mathcal{P}_2\).}
Consider the blow-up \(\mathbb F_1\) of \(\mathbb P^2\) at one point. We take for \(\omega_{\mathbb F_1}\) Calabi's extremal metric in \(2\pi c_1(\mathbb F_1)\) \cite{Cal} (see \cite[Section~3.2]{HM} for its expression in moment coordinates). We know from \cite[Theorem~1.8]{MG} that its scalar curvature cannot be constant. Since \(-\omega_{\mathbb F_1}\) represents the curvature class of \(K_{\mathbb F_1}\), by the K\"ahler \(dd^c\)-lemma we can choose a Hermitian metric \(h\) on this bundle with curvature \(-\omega_{\mathbb F_1}\).

As in \cite[Chapter~11]{OVbook}, we remove the zero section and identify \(v\) with \(e^{-3}v\). In this way we get an elliptic bundle \(\pi:M\to\mathbb F_1\) with fiber \(\mathbb C^*/\langle e^{-3}\rangle\). If we put \(\varphi=(|v|_h^2)^{1/3}\) before taking the quotient, we have
\[
 \varphi(e^{-3}v)=e^{-2}\varphi(v),\qquad
 \omega_0=dd^c\log\varphi=\tfrac23\pi^*\omega_{\mathbb F_1}.
\]
In particular \(\theta=-d\log\varphi\) and \(\omega=\varphi^{-1}dd^c\varphi\) are defined on \(M\). Let \(X\) be the vector field corresponding to \(v\mapsto e^{-3t/2}v\). Under this action \(\varphi\) is multiplied by \(e^{-t}\) and \(\omega\) is unchanged, whereas the flow of \(IX\) acts by rotations leaving \(\varphi\) unchanged. Thus \(\theta(X)=1,\ \theta(IX)=0\). Furthermore the kernel of \(\omega_0\) consists just of the vertical directions. Hence \(\omega=\omega_0+\theta\wedge\theta^c>0\) and
\[
 g(X,\cdot)=\theta,\qquad |\theta|_g=1,\qquad
 2\nabla^g\theta=\mathcal L_Xg+d\theta=0 .
\]
We note that the vertical holomorphic tangent line has a nowhere vanishing section given by the Euler field along the fibers. Therefore, from the tangent sequence and \eqref{eq:cover}, we get
\[
 2\pi c_1(M)=[\pi^*\omega_{\mathbb F_1}]=\tfrac32[\omega_0]=0,\qquad
 \rho^D=\pi^*(\operatorname{Ric}(\omega_{\mathbb F_1})-\omega_{\mathbb F_1}).
\]

If we take \(a=1\) in the moment coordinates of \cite[Section~3.2]{HM}, the Riemannian scalar curvature on \(\mathbb F_1\) is \((12(x_1+x_2)+42)/11\). Taking into account the factor \(3/2\) in tracing with respect to \(\omega_0\), we have by \eqref{eq:real}
\[
 \operatorname{tr}_g\operatorname{Ric}(D)=\frac{18(x_1+x_2)-3}{11},
 \qquad x_1,x_2\ge-1,\quad -1\le x_1+x_2\le1 .
\]
On this polygon of area \(4\), the mean values of \(x_1+x_2\) and \((x_1+x_2)^2\) are \(1/6\) and \(1/3\), respectively. The image of the volume measure of the base is \((2\pi)^2dx_1dx_2\). Restricting \(\theta\wedge\theta^c\) to a fiber, we get \(\tfrac49d\log|v|\wedge d\arg v\), whose integral is \(8\pi/3\). So if we integrate first along the fibers, using \(dV_g=\tfrac12\omega_0^2\wedge\theta\wedge\theta^c\), we obtain
\[
 \operatorname{Vol}(g)=\frac{512\pi^3}{27},\qquad
 \int_M\operatorname{tr}_g\operatorname{Ric}(D)\,dV_g=0,\qquad
 \frac{1}{\operatorname{Vol}(g)}\int_M|\operatorname{tr}_g\operatorname{Ric}(D)|^2\,dV_g=\frac9{11}.
\]
As the transverse metric is still extremal after multiplication by a positive constant, it follows from Theorem~\ref{thm:main}\textup{(iii)} and \eqref{eq:direct} that
\[
 d\mathcal P_2(\omega)=d\mathcal P_2([\omega])=0,\qquad
 \mathcal P_2(\omega)=\mathcal P_2([\omega])=\frac{16\sqrt6}{11}\pi^{3/2}>0 .
\]
In this example \(s_g\) has mean \(3\), so that we have \(b=1\) in \eqref{eq:scale-solution}. If \(M\) admitted an Einstein--Weyl class, then by Proposition~\ref{prop:extremal} the trace computed above would vanish identically, a contradiction.

\subsection{A spectral criterion at an extremal metric}
For the metric just constructed the trace vanishes in the mean only. We now give a criterion in terms of the basic spectrum for it to vanish identically.

\begin{theorem}[Basic spectral inequality]
\label{thm:extremal-spectrum}
Let \(\omega\) be a unit-Lee Vaisman form. Suppose that \(\omega_0\) is extremal, \(c_1(M)=0\) and \(\int_M\operatorname{tr}_{\omega_0}\rho^D\,dV_g=0\).
Then \(\omega\) is Einstein--Weyl if and only if every smooth real basic function \(v\) of mean zero satisfies
\begin{equation}\label{eq:extremal-spectrum}
 \int_M\left(|\bar\partial_Bv|_{\omega_0}^2+\tfrac12(\operatorname{tr}_{\omega_0}\rho^D)v^2\right)dV_g\ge\tfrac n2\int_Mv^2\,dV_g .
\end{equation}
If \(\operatorname{Ric}(D)\ne0\), then some such \(v\not\equiv0\) satisfies
\begin{align}
 &\frac{\int_M\big(|\bar\partial_Bv|_{\omega_0}^2+\tfrac12(\operatorname{tr}_{\omega_0}\rho^D)v^2\big)dV_g}{\int_M v^2\,dV_g}\notag\\
 &\qquad<\frac n2-\frac{\int_M(\operatorname{tr}_{\omega_0}\rho^D)^2\,dV_g}{\operatorname{Vol}(g)}
 \max\left\{\frac{1}{2n},\frac{2}{3(n+\tfrac34\|\operatorname{tr}_{\omega_0}\rho^D\|_\infty)}\right\}.
 \label{eq:extremal-deficit}
\end{align}
\end{theorem}
\begin{proof}
\emph{Part 1. The basic spectrum and the divergence identity.}
Suppose first that \(\operatorname{Ric}(D)=0\). We can then replace \(\operatorname{Ric}^T(\omega_0)\) by \(\tfrac n2\omega_0\) in the integration by parts of Lemma~\ref{lem:variation}. Taking a real basic eigenfunction \(v\) with \(-\Delta_{\omega_0}v=\lambda v\), \(\lambda>0\), we get
\begin{align*}
 0\le\int_M|\bar\partial_B\nabla^{1,0}v|_{\omega_0}^2\,dV_g
 &=\int_M\big((\Delta_{\omega_0}v)^2-\tfrac n2|\bar\partial_Bv|_{\omega_0}^2\big)dV_g\\
 &=\lambda(\lambda-\tfrac n2)\int_Mv^2\,dV_g .
\end{align*}
Thus \(\lambda\ge n/2\). We can use the spectral decomposition of \(\Delta_g\) here, since the orthogonal projection onto the basic functions is given by the \(G\)-average and commutes with \(\Delta_g\). In view of \(\Delta_g=2\Delta_{\omega_0}\) on these functions, we obtain \eqref{eq:extremal-spectrum}.

Next, let \(\operatorname{Ric}(D)\ne0\). As the integral of the trace is zero by assumption, \eqref{eq:potential} gives
\[
 \rho^D=\mathrm{i}\partial_B\bar\partial_B f,\qquad
 \Delta_{\omega_0}f=\operatorname{tr}_{\omega_0}\rho^D .
\]
If the trace were constant, it would be zero, and then \(f\) would be constant as well, contrary to \(\rho^D\ne0\). Thus the trace takes both signs. By \eqref{eq:cover} it differs from \(s_g\) by a constant, so that we can use extremality to apply the divergence calculation of Proposition~\ref{prop:extremal} with \(v=\operatorname{tr}_{\omega_0}\rho^D\), \(b=1\), \(t=0\). In particular the left-hand side of \eqref{eq:extremal-divergence} is constant.
The first two terms integrate to zero, and
\[
 \int_M(\nabla^{1,0}\operatorname{tr}_{\omega_0}\rho^D)f\,dV_g
 =-\int_M(\operatorname{tr}_{\omega_0}\rho^D)\Delta_{\omega_0}f\,dV_g
 =-\int_M(\operatorname{tr}_{\omega_0}\rho^D)^2\,dV_g .
\]
The resulting divergence identity is (cf.\ \cite[Theorem~5.1(3)]{FOW})
\begin{equation}\label{eq:extremal-divergence}
 \Delta_{\omega_0}\operatorname{tr}_{\omega_0}\rho^D+\tfrac n2\operatorname{tr}_{\omega_0}\rho^D+(\nabla^{1,0}\operatorname{tr}_{\omega_0}\rho^D)f
 =-\frac{1}{\operatorname{Vol}(g)}\int_M(\operatorname{tr}_{\omega_0}\rho^D)^2\,dV_g .
\end{equation}

\emph{Part 2. The exponential test function.}
We choose the weight \(e^{-2\operatorname{tr}_{\omega_0}\rho^D/n}\) to give the last two terms on the left of \eqref{eq:extremal-divergence} equal integrals. Indeed,
\begin{align*}
 \int_M e^{-2\operatorname{tr}_{\omega_0}\rho^D/n}(\nabla^{1,0}\operatorname{tr}_{\omega_0}\rho^D)f\,dV_g
 &=-\tfrac n2\int_M(\nabla^{1,0}e^{-2\operatorname{tr}_{\omega_0}\rho^D/n})f\,dV_g\\
 &=\tfrac n2\int_M e^{-2\operatorname{tr}_{\omega_0}\rho^D/n}\operatorname{tr}_{\omega_0}\rho^D\,dV_g .
\end{align*}
Subtracting the mean from the square root of this weight, we take
\[
 v=e^{-\operatorname{tr}_{\omega_0}\rho^D/n}-\frac{\int_M e^{-\operatorname{tr}_{\omega_0}\rho^D/n}\,dV_g}{\operatorname{Vol}(g)} .
\]
Integration by parts shows that
\[
 \int_M e^{-2\operatorname{tr}_{\omega_0}\rho^D/n}\Delta_{\omega_0}\operatorname{tr}_{\omega_0}\rho^D\,dV_g
 =2n\int_M|\bar\partial_Bv|_{\omega_0}^2\,dV_g .
\]
The weighted integral of \eqref{eq:extremal-divergence} is therefore
\[
 2n\int_M|\bar\partial_Bv|_{\omega_0}^2\,dV_g
 =-\int_M\left(n\operatorname{tr}_{\omega_0}\rho^D+\frac{\int_M(\operatorname{tr}_{\omega_0}\rho^D)^2\,dV_g}{\operatorname{Vol}(g)}\right)e^{-2\operatorname{tr}_{\omega_0}\rho^D/n}\,dV_g .
\]
If we write the exponential as the square of the sum of \(v\) and the mean subtracted in defining \(v\), the terms containing \((\operatorname{tr}_{\omega_0}\rho^D)v^2\) cancel. Using the vanishing of the integrals of \(v\) and of the trace, we get
\begin{align*}
 &2n\int_M\left[\left(\tfrac n2-\tfrac12\operatorname{tr}_{\omega_0}\rho^D\right)v^2-|\bar\partial_Bv|_{\omega_0}^2\right]dV_g\\
 &=\frac{\int_M(\operatorname{tr}_{\omega_0}\rho^D)^2\,dV_g}{\operatorname{Vol}(g)}\int_Mv^2\,dV_g+
 \int_M\left(nv+(\operatorname{tr}_{\omega_0}\rho^D)\frac{\int_M e^{-\operatorname{tr}_{\omega_0}\rho^D/n}\,dV_g}{\operatorname{Vol}(g)}\right)^2dV_g .
\end{align*}
It is important here that the last integral is strictly positive. Indeed the trace has integral zero and is nonconstant. By strict convexity the mean of \(e^{-\operatorname{tr}_{\omega_0}\rho^D/n}\) is greater than \(1\). Thus at a zero of the trace we have \(v<0\) and the square is positive in a neighborhood of this point. We can now divide by \(2n\int_Mv^2\,dV_g\) to get the strict inequality with coefficient \(1/(2n)\).

\emph{Part 3. The quadratic test function.}
Comparing the two coefficients in \eqref{eq:extremal-deficit}, we need only consider \(0<\|\operatorname{tr}_{\omega_0}\rho^D\|_\infty<4n/9\), where the second one is larger. In this case we put
\[
 v=(n+\tfrac34\|\operatorname{tr}_{\omega_0}\rho^D\|_\infty)\operatorname{tr}_{\omega_0}\rho^D-(\operatorname{tr}_{\omega_0}\rho^D)^2+\frac{\int_M(\operatorname{tr}_{\omega_0}\rho^D)^2\,dV_g}{\operatorname{Vol}(g)} .
\]
Clearly \(v\) has mean zero and is positive at every zero of the trace. To compute its Dirichlet integral we multiply \eqref{eq:extremal-divergence} by \((\operatorname{tr}_{\omega_0}\rho^D)^k\), \(k=1,2,3\). In integrating the last term by parts, we use \(\Delta_{\omega_0}f=\operatorname{tr}_{\omega_0}\rho^D\) and differentiate \((\operatorname{tr}_{\omega_0}\rho^D)^{k+1}/(k+1)\). Thus
\begin{align*}
 &k\int_M(\operatorname{tr}_{\omega_0}\rho^D)^{k-1}|\bar\partial_B\operatorname{tr}_{\omega_0}\rho^D|_{\omega_0}^2\,dV_g\\
 &=\int_M(\operatorname{tr}_{\omega_0}\rho^D)^k\left(\tfrac n2\operatorname{tr}_{\omega_0}\rho^D-\frac{(\operatorname{tr}_{\omega_0}\rho^D)^2}{k+1}+\frac{\int_M(\operatorname{tr}_{\omega_0}\rho^D)^2\,dV_g}{\operatorname{Vol}(g)}\right)dV_g .
\end{align*}
Expanding
\[
 |\bar\partial_Bv|_{\omega_0}^2
 =(n+\tfrac34\|\operatorname{tr}_{\omega_0}\rho^D\|_\infty-2\operatorname{tr}_{\omega_0}\rho^D)^2|\bar\partial_B\operatorname{tr}_{\omega_0}\rho^D|_{\omega_0}^2 ,
\]
we see that the terms in \((n+\tfrac34\|\operatorname{tr}_{\omega_0}\rho^D\|_\infty)^2\) cancel below by the case \(k=1\).
Taking \(k=2,3\) for the linear and constant terms, respectively, gives
\begin{align*}
 &6\int_M\left[\left(\tfrac n2-\tfrac12\operatorname{tr}_{\omega_0}\rho^D\right)v^2-|\bar\partial_Bv|_{\omega_0}^2\right]dV_g\\
 &=\left(n+\tfrac32\|\operatorname{tr}_{\omega_0}\rho^D\|_\infty\right)
 \left(\int_M(\operatorname{tr}_{\omega_0}\rho^D)^4\,dV_g+3\frac{\big(\int_M(\operatorname{tr}_{\omega_0}\rho^D)^2\,dV_g\big)^2}{\operatorname{Vol}(g)}\right)\\
 &\quad-\int_M(\operatorname{tr}_{\omega_0}\rho^D)^5\,dV_g-2\frac{\int_M(\operatorname{tr}_{\omega_0}\rho^D)^2\,dV_g}{\operatorname{Vol}(g)}\int_M(\operatorname{tr}_{\omega_0}\rho^D)^3\,dV_g .
\end{align*}
To estimate the quotient, we subtract the required multiple of
\(\int_Mv^2\,dV_g\). Expanding \(v^2\) and using the zero mean of the trace, we get
\begin{align*}
 &6\int_M\left[\left(\tfrac n2-\tfrac12\operatorname{tr}_{\omega_0}\rho^D\right)v^2-|\bar\partial_Bv|_{\omega_0}^2\right]dV_g
 -\frac{4\int_M(\operatorname{tr}_{\omega_0}\rho^D)^2\,dV_g}{(n+\tfrac34\|\operatorname{tr}_{\omega_0}\rho^D\|_\infty)\operatorname{Vol}(g)}\int_Mv^2\,dV_g\\
 &=\int_M\left(n+\tfrac32\|\operatorname{tr}_{\omega_0}\rho^D\|_\infty-\operatorname{tr}_{\omega_0}\rho^D-\frac{4\int_M(\operatorname{tr}_{\omega_0}\rho^D)^2\,dV_g}{(n+\tfrac34\|\operatorname{tr}_{\omega_0}\rho^D\|_\infty)\operatorname{Vol}(g)}\right)\\
 &\hspace{33mm}\times\left((\operatorname{tr}_{\omega_0}\rho^D)^2-\frac{\int_M(\operatorname{tr}_{\omega_0}\rho^D)^2\,dV_g}{\operatorname{Vol}(g)}\right)^2dV_g\\
 &\quad+\frac{\int_M(\operatorname{tr}_{\omega_0}\rho^D)^2\,dV_g}{\operatorname{Vol}(g)}\left[3\|\operatorname{tr}_{\omega_0}\rho^D\|_\infty\int_M(\operatorname{tr}_{\omega_0}\rho^D)^2\,dV_g+4\int_M(\operatorname{tr}_{\omega_0}\rho^D)^3\,dV_g\right].
\end{align*}
Here \(n>\tfrac94\|\operatorname{tr}_{\omega_0}\rho^D\|_\infty\).
Bounding the mean square of the trace by \(\|\operatorname{tr}_{\omega_0}\rho^D\|_\infty^2\),
we see that the coefficient of the square exceeds
\((\tfrac94+\tfrac12-\tfrac43)\|\operatorname{tr}_{\omega_0}\rho^D\|_\infty
>\tfrac43\|\operatorname{tr}_{\omega_0}\rho^D\|_\infty\).
The trace changes sign, so its square is nonconstant.
We therefore obtain a strict lower bound by replacing this coefficient with \(\tfrac43\|\operatorname{tr}_{\omega_0}\rho^D\|_\infty\).
Completing the square, we can write this bound as
\begin{align*}
 &\tfrac43\|\operatorname{tr}_{\omega_0}\rho^D\|_\infty\int_M
 \left((\operatorname{tr}_{\omega_0}\rho^D)^2-\frac{\int_M(\operatorname{tr}_{\omega_0}\rho^D)^2\,dV_g}{\operatorname{Vol}(g)}
 +\frac{3(\operatorname{tr}_{\omega_0}\rho^D)\int_M(\operatorname{tr}_{\omega_0}\rho^D)^2\,dV_g}{2\|\operatorname{tr}_{\omega_0}\rho^D\|_\infty\operatorname{Vol}(g)}\right)^2dV_g\\
 &\quad+\frac{3\big(\int_M(\operatorname{tr}_{\omega_0}\rho^D)^2\,dV_g\big)^2}{\|\operatorname{tr}_{\omega_0}\rho^D\|_\infty\operatorname{Vol}(g)}
 \left(\|\operatorname{tr}_{\omega_0}\rho^D\|_\infty^2-\frac{\int_M(\operatorname{tr}_{\omega_0}\rho^D)^2\,dV_g}{\operatorname{Vol}(g)}\right)\ge0 .
\end{align*}
Dividing the strict inequality by \(6\int_Mv^2\,dV_g\) gives the second bound.
Together with Part~2 this proves \eqref{eq:extremal-deficit}, which contradicts \eqref{eq:extremal-spectrum}.
\end{proof}

\section{Existence Criteria for Einstein--Weyl Metrics}
\label{sec:existence}

\subsection{Compactness under an upper bound on the transverse forms}
In the Sasaki setting, He and Li \cite[Theorem~6.7]{HeLi} constructed the greatest
\(d_1\)-lower semicontinuous extension of the \(K\)-energy to the finite energy
space, and He \cite[Theorem~5.4]{He} proved the smoothness of its minimizers. We
give here a direct compactness argument for Vaisman metrics under a uniform upper
bound on the transverse forms. The proof uses the transverse Monge--Ampère equation
and the strict concavity of the logarithmic determinant. It requires neither a
uniform lower bound on the transverse forms nor a regularity theorem for finite
energy minimizers.
Fix a unit-Lee Vaisman form \(\omega^V\) with Lee field \(X\). Given a sequence of preferred metrics or LCK classes, denote the averages in Lemma~\ref{lem:avg} by \(\bar\omega_j\) and put \(\bar\omega_{0,j}=-d\bar\theta_j^c\).

\begin{theorem}[Compactness of the transverse forms]
\label{thm:finiteexist}
Let \(c_1(M)=0\). Then \(M\) admits an Einstein--Weyl LCK class if and only if
for some such sequence and some \(C\) independent of \(j\),
\begin{equation}\label{eq:finiteexist}
 \bar\omega_{0,j}\le C\omega_0^V,\qquad
 \frac{1}{\operatorname{Vol}(\bar g_j)}\int_M|\operatorname{tr}_{\bar g_j}\operatorname{Ric}(\bar D_j)|\,dV_{\bar g_j}\longrightarrow0.
\end{equation}
In this case \(\bar\theta_j(X)\to b=2\int_M s_{g^V}\,dV_{g^V}/(n(n-1)\operatorname{Vol}(g^V))>0\),
and a subsequence of \(\bar\omega_{0,j}\) converges in every \(L^q(g^V)\), \(1\le q<\infty\),
to the transverse form of a smooth Einstein--Weyl Vaisman metric.
\end{theorem}
\begin{proof}
If an Einstein--Weyl class is given, take its unit-Lee Vaisman representative for every \(j\). Then the first inequality in \eqref{eq:finiteexist} follows from compactness and the integral in the second condition is zero.

\emph{Part 1. The Lee class and basic potentials.}
We prove the converse. Let \eqref{eq:finiteexist} hold. It follows from \eqref{eq:real} and \eqref{eq:powers} that
\[
 \left|\frac{2\int_M s_{g^V}\,dV_{g^V}}{\bar\theta_j(X)\operatorname{Vol}(g^V)}-n(n-1)\right|
 \le\frac{\int_M|\operatorname{tr}_{\bar g_j}\operatorname{Ric}(\bar D_j)|\,dV_{\bar g_j}}{\operatorname{Vol}(\bar g_j)}\longrightarrow0.
\]
The fraction inside the absolute value tends to \(n(n-1)>0\). Since \(\bar\theta_j(X)>0\), we obtain \(\int_M s_{g^V}\,dV_{g^V}>0\) and \(\bar\theta_j(X)\to b>0\).
It follows from \eqref{eq:potential} and the proof of \eqref{eq:split} that there are real basic functions \(f,u_j\) satisfying
\[
 \mathrm{i}\partial_B\bar\partial_B f=\operatorname{Ric}^T(\omega_0^V)-\tfrac{nb}2\omega_0^V,\quad
 \bar\omega_{0,j}=\bar\theta_j(X)\omega_0^V+\mathrm{i}\partial_B\bar\partial_Bu_j,\quad
 \int_M u_j\,dV_{g^V}=0.
\]
As \(0<\operatorname{tr}_{\omega_0^V}\bar\omega_{0,j}\le(n-1)C\), the elliptic estimate for functions of mean zero gives, for \(1<q<\infty\),
\[
 \|u_j\|_{W^{2,q}(g^V)}
 \le C_q\|\Delta_{g^V}u_j\|_{L^q(g^V)}
 =2C_q\|\operatorname{tr}_{\omega_0^V}\bar\omega_{0,j}-(n-1)\bar\theta_j(X)\|_{L^q(g^V)}\le C'_q.
\]
For \(q>2n/(1-\alpha)\), the embedding into \(C^{1,\alpha}(M)\) is compact. Thus, taking a diagonal subsequence as \(\alpha\uparrow1\), we may assume that \(u_j\to u\) in every \(C^{1,\alpha}\), \(0<\alpha<1\). In particular, \(Xu=(IX)u=0\). Choose the additive constant in \(f\) so that \(\int_M e^{f-nu/2}\,dV_{g^V}=b^{n-1}\operatorname{Vol}(g^V)\).
With the following coefficient of \(u_j\), the terms in \(\omega_0^V\) cancel in the transverse Ricci formula, and we get
\[
 \mathrm{i}\partial_B\bar\partial_B\left(f-\frac{nb\,u_j}{2\bar\theta_j(X)}
 -\log\frac{\bar\omega_{0,j}^{n-1}}{(\omega_0^V)^{n-1}}\right)
 =\operatorname{Ric}^T(\bar\omega_{0,j})-\frac{nb}{2\bar\theta_j(X)}\bar\omega_{0,j}.
\]
Taking the trace with respect to \(\bar\omega_{0,j}\), multiplying by \(2\) and using \eqref{eq:real}, we obtain
\begin{equation}\label{eq:limitlog}
 -\Delta_{\bar g_j}\log\left(e^{-f+\frac{nb\,u_j}{2\bar\theta_j(X)}}
 \frac{\bar\omega_{0,j}^{n-1}}{(\omega_0^V)^{n-1}}\right)
 =\operatorname{tr}_{\bar g_j}\operatorname{Ric}(\bar D_j)+n(n-1)\left(1-\frac b{\bar\theta_j(X)}\right).
\end{equation}

\emph{Part 2. Convergence of the volume ratios.}
We first note two consequences of the upper bound in \eqref{eq:finiteexist}. Taking the determinant and passing to the inverse, respectively, we get
\[
0<\frac{\bar\omega_{0,j}^{n-1}}{(\omega_0^V)^{n-1}}\le C^{n-1},
\qquad (g_0^V)^{-1}\le C(\bar g_{0,j})^{-1}\quad\text{on basic covectors}.
\]
As \(u_j\to u\) uniformly and \(\bar\theta_j(X)\to b>0\), the determinant bound controls the argument of the logarithm in \eqref{eq:limitlog} from above. Also, by \eqref{eq:measure},
\[
 e^{-f+\frac{nb\,u_j}{2\bar\theta_j(X)}}\frac{\bar\omega_{0,j}^{n-1}}{(\omega_0^V)^{n-1}}\,dV_{g^V}
 =\frac{e^{-f+\frac{nb\,u_j}{2\bar\theta_j(X)}}}{\bar\theta_j(X)^2}\,dV_{\bar g_j}
 \le C_1\,dV_{\bar g_j}.
\]
Using this estimate for the volume forms and the preceding inequality for basic covectors, we can integrate by parts to get
\begin{align*}
 &\int_M\left|d\left(e^{-f+\frac{nb\,u_j}{2\bar\theta_j(X)}}
             \frac{\bar\omega_{0,j}^{n-1}}{(\omega_0^V)^{n-1}}\right)\right|^2_{g^V}\,dV_{g^V}\\
 &\le C'\int_M e^{-f+\frac{nb\,u_j}{2\bar\theta_j(X)}}\frac{\bar\omega_{0,j}^{n-1}}{(\omega_0^V)^{n-1}}
 \left|d\log\left(e^{-f+\frac{nb\,u_j}{2\bar\theta_j(X)}}\frac{\bar\omega_{0,j}^{n-1}}{(\omega_0^V)^{n-1}}\right)\right|_{\bar g_j}^2\,dV_{\bar g_j}\\
 &=-C'\int_M e^{-f+\frac{nb\,u_j}{2\bar\theta_j(X)}}\frac{\bar\omega_{0,j}^{n-1}}{(\omega_0^V)^{n-1}}
 \Delta_{\bar g_j}\log\left(e^{-f+\frac{nb\,u_j}{2\bar\theta_j(X)}}\frac{\bar\omega_{0,j}^{n-1}}{(\omega_0^V)^{n-1}}\right)dV_{\bar g_j}\\
 &\le C''\left(\int_M|\operatorname{tr}_{\bar g_j}\operatorname{Ric}(\bar D_j)|\,dV_{\bar g_j}
 +\bar\theta_j(X)^{n+1}\operatorname{Vol}(g^V)\left|1-\frac b{\bar\theta_j(X)}\right|\right)\longrightarrow0.
\end{align*}
Here the convergence to zero follows from \eqref{eq:limitlog}, \eqref{eq:finiteexist} and convergence of the volumes. We did not use a uniform lower bound for the volume ratios.

Now we apply Poincar\'e's inequality with respect to the fixed metric \(g^V\) to the argument of the logarithm. Its difference from its mean tends to zero in \(L^2(g^V)\). As the means are bounded we can take a subsequence on which they converge. Thus the argument of the logarithm converges to a constant in \(L^2(g^V)\). Multiplying by \(e^{f-nb\,u_j/(2\bar\theta_j(X))}\), which converges uniformly to \(e^{f-nu/2}\), we see that the volume ratios tend to the product of this constant and \(e^{f-nu/2}\). To determine the constant we use \eqref{eq:stokes} and the choice of the additive constant in \(f\). In fact,
\[
 \int_M\frac{\bar\omega_{0,j}^{n-1}}{(\omega_0^V)^{n-1}}\,dV_{g^V}
 =\bar\theta_j(X)^{n-1}\operatorname{Vol}(g^V)\to\int_M e^{f-nu/2}\,dV_{g^V}.
\]
Hence the constant is \(1\) and \(\bar\omega_{0,j}^{n-1}/(\omega_0^V)^{n-1}\to e^{f-nu/2}\) in \(L^2(g^V)\).

\emph{Part 3. Strong convergence of the transverse forms.}
If we join \(\bar\omega_{0,j}\) and \(\bar\omega_{0,k}\) by a segment, the same \(C\) as in \eqref{eq:finiteexist} works at each point of the segment. Thus for \(0\le t\le1\),
\begin{align*}
 \frac{d^2}{dt^2}\log\frac{((1-t)\bar\omega_{0,j}+t\bar\omega_{0,k})^{n-1}}{(\omega_0^V)^{n-1}}
 &=-|\bar\omega_{0,j}-\bar\omega_{0,k}|_{(1-t)\bar\omega_{0,j}+t\bar\omega_{0,k}}^2\\
 &\le-C^{-2}|\bar\omega_{0,j}-\bar\omega_{0,k}|_{\omega_0^V}^2.
\end{align*}
It follows that we can add \(t^2|\bar\omega_{0,j}-\bar\omega_{0,k}|_{\omega_0^V}^2/(2C^2)\) to the logarithm without losing concavity. If we apply concavity at \(t=1/2\) and use \(e^t\ge1+t\), we get
\[
 \frac{((\bar\omega_{0,j}+\bar\omega_{0,k})/2)^{n-1}}{(\omega_0^V)^{n-1}}
 \ge\sqrt{\frac{\bar\omega_{0,j}^{n-1}}{(\omega_0^V)^{n-1}}
          \frac{\bar\omega_{0,k}^{n-1}}{(\omega_0^V)^{n-1}}}
 \left(1+\frac{|\bar\omega_{0,j}-\bar\omega_{0,k}|_{\omega_0^V}^2}{8C^2}\right).
\]
In the last expression the geometric mean is between the two volume ratios and thus also converges to \(e^{f-nu/2}\) in \(L^1(g^V)\). We note that
\(-C\omega_0^V\le\bar\omega_{0,j}-\bar\omega_{0,k}\le C\omega_0^V\).
Each relative eigenvalue lies in \([-C,C]\), so
\[
 1+\frac{|\bar\omega_{0,j}-\bar\omega_{0,k}|_{\omega_0^V}^2}{8C^2}
 \le 1+\frac{n-1}{8}.
\]
With this uniform bound, replacing the geometric mean by \(e^{f-nu/2}\)
changes the integral by \(o(1)\). Applying \eqref{eq:stokes} at the midpoint,
we obtain
\begin{align*}
 &\frac{\min_M e^{f-nu/2}}{8C^2}\int_M|\bar\omega_{0,j}-\bar\omega_{0,k}|_{\omega_0^V}^2\,dV_{g^V}\\
 &\qquad\le\left(\frac{\bar\theta_j(X)+\bar\theta_k(X)}2\right)^{n-1}\operatorname{Vol}(g^V)
 -\int_M e^{f-nu/2}\,dV_{g^V}+o(1)\to0.
\end{align*}
Thus we have a Cauchy sequence in \(L^2(g^V)\), since the fixed weight \(e^{f-nu/2}\) is strictly positive. The convergence holds also in \(L^q(g^V)\), by H\"older's inequality for \(1\le q<2\) and by interpolation with the uniform \(L^\infty\) bound for \(2<q<\infty\). We already know the limit in the sense of distributions from the uniform convergence of \(u_j\). Taking a further subsequence so that both the forms and the volume ratios converge almost everywhere, we obtain
\begin{equation}\label{eq:limitma}
 \omega_{0,\infty}=b\omega_0^V+\mathrm{i}\partial_B\bar\partial_B u,\qquad
 \omega_{0,\infty}^{n-1}=e^{f-nu/2}(\omega_0^V)^{n-1},\qquad
 \frac{\min_M e^{f-nu/2}}{C^{n-2}}\omega_0^V\le\omega_{0,\infty}\le C\omega_0^V.
\end{equation}
In fact, almost everywhere the product of the eigenvalues is \(e^{f-nu/2}\), and if we omit any one of them the product of the remaining \(n-2\) is bounded above by \(C^{n-2}\).

\emph{Part 4. Regularity and recovery of the metric.}
The functions \(u_j,u,f\) and the volume ratios are basic.
Fix the leaf coordinate in a foliated chart. On the transverse ball,
\[
 \mathrm{i}\partial\bar\partial\big(2\bar\theta_j(X)\log\varphi^V+u_j\big)
 =\bar\omega_{0,j}>0 .
\]
These plurisubharmonic potentials converge locally uniformly to
\(2b\log\varphi^V+u\). Integrating out the leaf coordinate on smaller
product charts gives \(L^1_{\rm loc}\) convergence of the volume ratios
on the ball. By Bedford and Taylor \cite[Proposition~2.3]{BT}
and \eqref{eq:limitma},
\[
 \big(\mathrm{i}\partial\bar\partial(2b\log\varphi^V+u)\big)^{n-1}
 =\lim_j\bar\omega_{0,j}^{n-1}=e^{f-nu/2}(\omega_0^V)^{n-1}
 \quad\text{weakly}.
\]
Here \(0\le\sum_i(2b\log\varphi^V+u)_{i\bar i}\le C\sum_i(g_0^V)_{i\bar i}\) and \((e^{f-nu/2}\det g_0^V)^{1/(n-1)}\) is positive and locally \(C^\alpha\). \mbox{Theorem~1.2} and Remark~1.4 of \cite{Wang} give \(u\in C^{2,\alpha}_{\rm loc}\), possibly after decreasing \(\alpha\).
For each real coordinate direction \(e\), integrating the differential of the log determinant between the Hessians at \(z\) and \(z+e/j\) gives
\begin{align*}
 &j\big[(f-nu/2+\log\det g_0^V)(z+e/j)-(f-nu/2+\log\det g_0^V)(z)\big]\\
 &=j\int_0^1\frac{d}{dt}\log
 \frac{\big((1-t)\omega_{0,\infty}(z)+t\omega_{0,\infty}(z+e/j)\big)^{n-1}}
 {(\omega_0^V(z))^{n-1}}\,dt\\
 &=\int_0^1\operatorname{tr}_{(1-t)\omega_{0,\infty}(z)+t\omega_{0,\infty}(z+e/j)}
 \Big(\mathrm{i}\partial\bar\partial\big\{j\big[(2b\log\varphi^V+u)(z+e/j)\\
 &\hspace{78mm}-(2b\log\varphi^V+u)(z)\big]\big\}\Big)\,dt.
\end{align*}
On each smaller ball the left-hand side is bounded in \(C^\alpha\), while the first derivatives of the potential bound its difference quotients in \(C^0\). In view of the \(C^{2,\alpha}\) estimate and \eqref{eq:limitma}, the equation is uniformly elliptic with coefficients uniformly bounded in \(C^\alpha\). Applying the interior Schauder estimates to the difference quotients, we obtain a uniform \(C^{2,\alpha}\) bound. On a smaller ball we can thus take a subsequence converging in \(C^2\), and the H\"older bound for the second derivatives passes to the limit. It follows that \(u\in C^{3,\alpha}\) and
\[
 \operatorname{tr}_{\omega_{0,\infty}}
 \big(\mathrm{i}\partial\bar\partial\,\partial_e(2b\log\varphi^V+u)\big)
 =\partial_e(f-nu/2+\log\det g_0^V).
\]
We can now repeat the same argument with coefficients of class \(C^{1,\alpha}\) and continue inductively. This proves smoothness in the transverse directions, hence \(u\in C^\infty(M)\) as \(u\) is basic. From \eqref{eq:limitma} we have
\[
 \operatorname{Ric}^T(\omega_{0,\infty})=\operatorname{Ric}^T(\omega_0^V)-\mathrm{i}\partial_B\bar\partial_B(f-nu/2)
 =\tfrac n2(b\omega_0^V+\mathrm{i}\partial_B\bar\partial_Bu)=\tfrac n2\omega_{0,\infty}.
\]
It follows from \eqref{eq:power}, \eqref{eq:basic-path} and \eqref{eq:cover} that
\begin{equation}\label{eq:recovered}
 \varphi_\infty=(\varphi^V)^b e^{u/2},\qquad
 \varphi_\infty^{-1}dd^c\varphi_\infty
 =\omega_{0,\infty}+(b\theta^V-\tfrac12du)\wedge\big(b(\theta^V)^c-\tfrac12d^cu\big)
\end{equation}
defines a metric with Lee form \(\theta_\infty=b\theta^V-\tfrac12du\)
and \(\rho^{D_\infty}=0\). Since \(u\) is basic,
\[
 g_\infty(X/b,\cdot)=\theta_\infty,\qquad
 \theta_\infty(X/b)=1,\qquad \mathcal L_Xg_\infty=0 .
\]
Thus \(2\nabla^{g_\infty}\theta_\infty
=b^{-1}\mathcal L_Xg_\infty+d\theta_\infty=0\).
The metric is unit-Lee Vaisman with Lee class \(b[\theta^V]\).
\end{proof}
By Theorem~\ref{thm:main} both the metric in \eqref{eq:recovered} and its conformal class are critical. Also \(b_1(M)=1\) by \cite[Corollary~41.9]{OVbook}.

\begin{corollary}[A criterion in terms of the trace functional]
\label{cor:onevalue}
Let \(c_1(M)=0\), \(\int_M s_{g^V}\,dV_{g^V}>0\) and \(1<p<\infty\).
Then \(M\) admits an Einstein--Weyl LCK class if and only if for some sequence
of preferred metrics or LCK classes, \(\bar\omega_{0,j}\le C\omega_0^V\) and
\(\mathcal{P}_p(\omega_j)\to0\) or \(\mathcal{P}_p([\omega_j])\to0\), respectively.
The subsequence conclusion of Theorem~\ref{thm:finiteexist} holds.
\end{corollary}
\begin{proof}
The constant sequence in Theorem~\ref{thm:finiteexist} proves necessity.
Conversely, nonnegativity of the correction implies
\(\mathcal{P}_p(\bar\omega_j)\to0\).
By \eqref{eq:real}, \eqref{eq:powers} and H\"older's inequality,
\begin{align*}
 &\operatorname{Vol}(g^V)^{1/(n+1)}
 \left|\frac{2}{\operatorname{Vol}(g^V)}\int_M s_{g^V}\,dV_{g^V}
 -n(n-1)\bar\theta_j(X)\right|\\
 &\quad=\operatorname{Vol}(\bar g_j)^{1/(n+1)-1}
 \left|\int_M\operatorname{tr}_{\bar g_j}\operatorname{Ric}(\bar D_j)\,dV_{\bar g_j}\right|\\
 &\quad\le\frac{\operatorname{Vol}(\bar g_j)^{1/(n+1)}}{\operatorname{Vol}(\bar g_j)}
 \int_M|\operatorname{tr}_{\bar g_j}\operatorname{Ric}(\bar D_j)|\,dV_{\bar g_j}
 \le\mathcal{P}_p(\bar\omega_j)^{1/p}\to0.
\end{align*}
The left side tends to zero, giving \(\bar\theta_j(X)\to b>0\) and \(\operatorname{Vol}(\bar g_j)\to b^{n+1}\operatorname{Vol}(g^V)>0\).
Dividing the middle term by \(\operatorname{Vol}(\bar g_j)^{1/(n+1)}\), we get \eqref{eq:finiteexist} and can apply Theorem~\ref{thm:finiteexist}.
\end{proof}

\subsection{An existence criterion at a single Vaisman metric}
Fix a unit-Lee Vaisman metric \(\omega=\varphi^{-1}dd^c\varphi\).
Under the spectral assumption below, a sufficiently small \(C^\alpha\)
norm of the normalized transverse Ricci potential ensures the existence
of an Einstein--Weyl metric in the same Lee class.
We vary \(\varphi\) as in \eqref{eq:basic-path}, with \(u\) real, basic
and of mean zero.

In the \(L^p\) norm we divide the integral by the volume, i.e., \(\|v\|_{L^p}^p=\operatorname{Vol}(g)^{-1}\int_M|v|^p\,dV_g\). Let \(0<\alpha<1\) and put \(\|v\|_{C^\alpha}=\|v\|_\infty+[v]_\alpha\). In taking the H\"older quotient of a transverse endomorphism, we compare the two values by parallel translation with respect to a fixed unitary connection and use the operator norm. For points at distance less than the injectivity radius of \(g\), parallel translation is along the unique minimizing geodesic. We take \(\|\omega_0^{-1}(\mathrm{i}\partial_B\bar\partial_Bu)\|_{C^\alpha}\) as one of the terms defining \(\|u\|_{C^{2,\alpha}}\).

\begin{theorem}[Existence in a fixed Lee class]
\label{thm:one-metric}
Let \(f\) be smooth, real and basic, with
\[
 \operatorname{Ric}^T(\omega_0)-\tfrac n2\omega_0=\mathrm{i}\partial_B\bar\partial_Bf,\qquad
 \int_Mf\,dV_g=0 .
\]
Let
\[
 \mathcal H_B=\left\{v\in L^2(M,\mathbb R;dV_g)\ \middle|\
 \av{v}=v,\quad \int_Mv\,dV_g=0\right\}.
\]
On \(\mathcal H_B\), assume that for some \(K>0\) and all
\(v\in\mathcal H_B\cap C^\alpha(M)\),
\begin{equation}\tag{S}\label{eq:basic-spectrum}
 \tfrac n2\notin\operatorname{Spec}(-\Delta_{\omega_0}),\qquad
 \|(\Delta_{\omega_0}+n/2)^{-1}v\|_{C^{2,\alpha}}\le K\|v\|_{C^\alpha}.
\end{equation}
Suppose in addition that the Ricci potential satisfies
\begin{equation}\label{eq:single-test}
 \|f\|_{C^\alpha}\le\frac{3}{4K(1+4(n-1)K)} .
\end{equation}
Then there is a unique mean-zero basic function \(u\) with
\(\|u\|_{C^{2,\alpha}}\le(1+4(n-1)K)^{-1}\) for which \(\varphi e^{u/2}\)
gives an Einstein--Weyl Vaisman metric. Its Lee class is \([\theta]\).
If a compact group of holomorphic isometries preserves the reference structure,
we may restrict the spectrum, the estimate and the uniqueness assertion to
invariant functions.
\end{theorem}

\begin{proof}
\emph{Part 1. The inverse on basic functions.}
Taking the trace, we have \(\Delta_g f=2s_g-n(n-1)\).
For any holomorphic isometry \(\tau\) preserving the reference structure,
\[
 \Delta_g(\tau^*f-f)=\tau^*(2s_g-n(n-1))-(2s_g-n(n-1))=0,\qquad
 \int_M(\tau^*f-f)\,dV_g=0 .
\]
The mean-zero harmonic function \(\tau^*f-f\) vanishes.
The orthogonal projection onto \(\mathcal H_B\) sends \(v\) to
\(\av{v}-\operatorname{Vol}(g)^{-1}\int_Mv\,dV_g\).
As \(G\) acts by isometries, for smooth \(v\) we can write
\[
 \Delta_g\left(\av{v}-\frac{1}{\operatorname{Vol}(g)}\int_Mv\,dV_g\right)
 =\av{\Delta_g v}
 =\av{\Delta_g v}-\frac{1}{\operatorname{Vol}(g)}\int_M\Delta_g v\,dV_g .
\]
For the invariant subspace, average also over the compact symmetry group.

Given \(v\) in the space under consideration, we can solve \((\Delta_{\omega_0}+n/2)u=v\) there by the spectral assumption. To see that we have \((\Delta_g+n)u=2v\) in distributions on \(M\), it suffices to project any smooth test function on this space and to use the equality \(\Delta_g=2\Delta_{\omega_0}\) on basic functions (Section~\ref{sec:Lee}). For transverse elliptic theory and the basic Hodge decomposition we refer to \cite[Theorems~2.8.7 and~3.2.5]{EKA}.

If the subspace is zero, \(u=f=0\) suffices by \eqref{eq:cover}.
Otherwise the Schauder estimate, spectral decomposition and
\(\|\cdot\|_{L^2}\le\|\cdot\|_{C^\alpha}\) give
\begin{align*}
 \|v\|_{C^{2,\alpha}}
 &\le C\big(\|(\Delta_{\omega_0}+n/2)v\|_{C^\alpha}+\|v\|_{L^2}\big)\\
 &\le C\big(1+\operatorname{dist}(\tfrac n2,\operatorname{Spec}(-\Delta_{\omega_0}))^{-1}\big)
       \|(\Delta_{\omega_0}+n/2)v\|_{C^\alpha}.
\end{align*}

\emph{Part 2. The equation for the potential.}
The determinant identity in \eqref{eq:limitma} with \(b=1\) and
\(\omega_0^V=\omega_0\) is the transverse Monge--Ampère equation used here.
Normalizing \(f\) to have mean zero introduces an additive constant
in the logarithmic equation. See also \cite[Section~5]{OVEW}.
For \(\omega_0+\mathrm{i}\partial_B\bar\partial_Bu>0\), we have
\begin{align*}
 &\operatorname{Ric}^T(\omega_0+\mathrm{i}\partial_B\bar\partial_Bu)-\tfrac n2(\omega_0+\mathrm{i}\partial_B\bar\partial_Bu)\\
 &=\mathrm{i}\partial_B\bar\partial_B\left(
 f-\log\frac{(\omega_0+\mathrm{i}\partial_B\bar\partial_Bu)^{n-1}}{\omega_0^{n-1}}-\tfrac n2u\right).
\end{align*}
Taking the trace shows that the left-hand side vanishes exactly when the
function in parentheses is constant. The logarithm has linearization
\(\Delta_{\omega_0}\) at zero. Subtracting the mean of the logarithm and starting with
\(u_0=0\), we solve
\begin{align*}
 (\Delta_{\omega_0}+n/2)u_{j+1}
 &=f+\Delta_{\omega_0}u_j-\log\frac{(\omega_0+\mathrm{i}\partial_B\bar\partial_Bu_j)^{n-1}}{\omega_0^{n-1}}\\
 &\quad+\frac1{\operatorname{Vol}(g)}\int_M\log\frac{(\omega_0+\mathrm{i}\partial_B\bar\partial_Bu_j)^{n-1}}{\omega_0^{n-1}}\,dV_g .
\end{align*}
The last integral is taken with respect to the initial metric, so that the right-hand side has integral zero at each step. In particular, for \(j=0\) we get \(u_1=(\Delta_{\omega_0}+n/2)^{-1}f\).

\emph{Part 3. The contraction estimate.}
For \(u,v\) in the closed ball and \(0\le t\le1\),
\[
 \|\omega_0^{-1}\big(\mathrm{i}\partial_B\bar\partial_B((1-t)v+tu)\big)\|_\infty
 \le (1-t)\|v\|_{C^{2,\alpha}}+t\|u\|_{C^{2,\alpha}}
 \le\frac{1}{1+4(n-1)K}.
\]
In particular,
\[
 \omega_0+\mathrm{i}\partial_B\bar\partial_B((1-t)v+tu)
 \ge\frac{4(n-1)K}{1+4(n-1)K}\omega_0 .
\]
For the difference of the logarithms we integrate with respect to \(t\) and subtract the linear term. This gives
\begin{align*}
 &\log\frac{(\omega_0+\mathrm{i}\partial_B\bar\partial_Bu)^{n-1}}{(\omega_0+\mathrm{i}\partial_B\bar\partial_Bv)^{n-1}}
-\Delta_{\omega_0}(u-v)\\
 &=\int_0^1\frac{d}{dt}
 \log\frac{(\omega_0+\mathrm{i}\partial_B\bar\partial_B((1-t)v+tu))^{n-1}}
                {\omega_0^{n-1}}\,dt-\Delta_{\omega_0}(u-v)\\
 &=\int_0^1\left(\operatorname{tr}_{\omega_0+\mathrm{i}\partial_B\bar\partial_B((1-t)v+tu)}-\operatorname{tr}_{\omega_0}\right)
                \big(\mathrm{i}\partial_B\bar\partial_B(u-v)\big)\,dt .
\end{align*}
Note that unitary parallel translation preserves the operator norm. So in the H\"older quotient of a product we can take the difference in each factor separately, which gives submultiplicativity of the \(C^\alpha\) norm. In particular, as the relative change of the metric has norm less than \(1\), we can estimate the inverse by its Neumann series and obtain
\begin{align*}
 \left\|\big(\omega_0+\mathrm{i}\partial_B\bar\partial_B((1-t)v+tu)\big)^{-1}
                     \omega_0-\operatorname{Id}\right\|_{C^\alpha}
 &\le\sum_{k=1}^\infty\big((1-t)\|v\|_{C^{2,\alpha}}+t\|u\|_{C^{2,\alpha}}\big)^k\\
 &\le\sum_{k=1}^\infty(1+4(n-1)K)^{-k}=\frac1{4(n-1)K}.
\end{align*}
In taking the trace we have a factor at most \(n-1\). If we subtract the mean, the supremum norm can at most double, while the H\"older seminorm does not change. Applying the estimate in Part~1 we can thus take \(2K(n-1)/(4(n-1)K)=1/2\) as a Lipschitz constant.

To check that the iterates stay in the ball, take \(v=0\) and \(u=u_j\).
For \(0\le t\le1\) we use \(t^k\le t\) for \(k\ge1\).
\[
 \sum_{k=1}^\infty t^k\|u_j\|_{C^{2,\alpha}}^k
 \le t\sum_{k=1}^\infty(1+4(n-1)K)^{-k}
 =\frac{t}{4(n-1)K}.
\]
Integration contributes the factor \(\int_0^1t\,dt=1/2\).
With \eqref{eq:basic-spectrum} and \eqref{eq:single-test},
\begin{align*}
 \|u_{j+1}\|_{C^{2,\alpha}}
 &\le K\|f\|_{C^\alpha}
 +2K(n-1)\int_0^1\frac{t\,dt}{4(n-1)K}\|u_j\|_{C^{2,\alpha}}\\
 &\le\frac{3}{4(1+4(n-1)K)}+\tfrac14\|u_j\|_{C^{2,\alpha}}
 \le\frac1{1+4(n-1)K}.
\end{align*}

\emph{Part 4. Convergence and regularity.}
We have thus obtained a contraction of the closed ball into itself. For its unique fixed point \(u\) we have
\begin{align*}
 \|u_{j+1}-u_j\|_{C^{2,\alpha}}
 &\le 2^{-j}\|u_1\|_{C^{2,\alpha}}\le 2^{-j}K\|f\|_{C^\alpha},\\
 \|u-u_j\|_{C^{2,\alpha}}
 &\le\sum_{\ell=j}^\infty 2^{-\ell}K\|f\|_{C^\alpha}
 =2^{1-j}K\|f\|_{C^\alpha}.
\end{align*}
If we let \(j\to\infty\) in the iteration, the terms in \(\Delta_{\omega_0}u\) cancel, giving
\[
 \log\frac{(\omega_0+\mathrm{i}\partial_B\bar\partial_Bu)^{n-1}}{\omega_0^{n-1}}
 =f-\tfrac n2u+\mathrm{constant}.
\]
Uniform ellipticity from Part~3 allows the difference quotient argument of Theorem~\ref{thm:finiteexist}, giving \(u\in C^\infty\).
Applying \(-\mathrm{i}\partial_B\bar\partial_B\) to the equation, we obtain
\[
 \operatorname{Ric}^T(\omega_0+\mathrm{i}\partial_B\bar\partial_Bu)
 =\operatorname{Ric}^T(\omega_0)-\mathrm{i}\partial_B\bar\partial_Bf+\tfrac n2\mathrm{i}\partial_B\bar\partial_Bu
 =\tfrac n2(\omega_0+\mathrm{i}\partial_B\bar\partial_Bu).
\]
The Lee form is \(\theta-\tfrac12du\) by \eqref{eq:cover} and \eqref{eq:basic-path}, and both the metric and its class are critical.
\end{proof}

\begin{corollary}[A curvature integral criterion]
\label{cor:surfacesingle}
Assume \eqref{eq:basic-spectrum}, \(c_1(M)=0\) and
\(\int_M\operatorname{tr}_g\operatorname{Ric}(D)\,dV_g=0\).
For \(n-1<p<\infty\),
\(0<\alpha<\min\{1,2-2(n-1)/p\}\), take \(K\) as above and
\(\|\Delta_{\omega_0}^{-1}v\|_{C^\alpha}\le K_\Delta\|v\|_{L^p}\)
on the same subspace. If
\begin{equation}\label{eq:oneinput}
 \frac{K_\Delta}{2\operatorname{Vol}(g)^{1/(n+1)}}\mathcal{P}_p(\omega)^{1/p}
 \le \frac{3}{4K(1+4(n-1)K)},
\end{equation}
then there is an Einstein--Weyl Vaisman metric with Lee class \([\theta]\).
We may replace \(\mathcal{P}_p(\omega)\) by \(\mathcal{P}_p([\omega])\).
\end{corollary}
\begin{proof}
For the inverse on basic functions of mean zero we have \(\Delta_{\omega_0}^{-1}=2\Delta_g^{-1}\) by averaging and uniqueness. We explain why \(p>n-1\) suffices here. If we take a relatively compact foliated chart \(P\times B\), a basic \(v\) is a function of the coordinates on \(B\) alone. Thus we can use the Sobolev embedding in real dimension \(2(n-1)\). For \(B'\Subset B\), combining this with the elliptic estimate on \(M\) we get
\[
 \|v\|_{C^\alpha(B')}\le C\|v\|_{W^{2,p}(B)}
 \le C'\|v\|_{W^{2,p}(M,g)}\le C''\|\Delta_{\omega_0}v\|_{L^p}.
\]
Taking finitely many such charts we obtain the required estimate for \(K_\Delta\). Now, according to \eqref{eq:real}, the integral condition in the corollary makes the coefficient of \(\omega_0\) in \eqref{eq:potential} zero. Thus for the invariant potential \(f\) of mean zero we have \(\Delta_{\omega_0}f=\tfrac12\operatorname{tr}_g\operatorname{Ric}(D)\). In particular,
\[
 \|f\|_{C^\alpha}\le K_\Delta\|\Delta_{\omega_0}f\|_{L^p}
 =\frac{K_\Delta\mathcal{P}_p(\omega)^{1/p}}{2\operatorname{Vol}(g)^{1/(n+1)}} .
\]
Hence \eqref{eq:oneinput} implies \eqref{eq:single-test} and we can use either value since \(\mathcal{P}_p(\omega)=\mathcal{P}_p([\omega])\). If we take \(n=p=2\), the condition becomes
\begin{equation}\label{eq:surfacevalues}
 K_\Delta\left(\frac{\mathcal{P}_2(\omega)}{4\operatorname{Vol}(g)^{2/3}}\right)^{1/2}
 \le\frac{3}{4K(1+4K)} .
\end{equation}
More generally, let \(g\) be a unit-Lee Vaisman metric with \(c_1(M)=0\) and positive mean Chern scalar curvature. Take \(b\) as in \eqref{eq:scale-solution}. Then \eqref{eq:powers} gives
\(\int_M\operatorname{tr}_{g_b}\operatorname{Ric}(D_b)\,dV_{g_b}=0\).
If the spectral hypothesis and \eqref{eq:oneinput} hold at \(g_b\), the metric obtained has Lee class \(b[\theta]\).
\end{proof}

\paragraph{Example. Initial metrics with nonzero Weyl Ricci tensor.}
Corollary~\ref{cor:surfacesingle} applies to the following small nontrivial
perturbations of the round transverse metric in a fixed Lee class.
Restriction to invariant basic functions excludes \(n/2\) from the round
spectrum. This spectral gap persists under the perturbation.
On the covering of the scalar Hopf surface take \(\varphi=|Z|^2\). In \(z=Z_1/Z_2\),
\[
 \omega_0=dd^c\log(1+|z|^2)=\frac{2\mathrm{i}\,dz\wedge d\bar z}{(1+|z|^2)^2},\qquad
 \operatorname{Ric}^T(\omega_0)=-\mathrm{i}\partial\bar\partial\log\frac2{(1+|z|^2)^2}=\omega_0 .
\]
Thus \(\rho^D=0\) by \eqref{eq:cover}, so \(c_1(M)=0\).
Consider the finite group generated by the change of sign of \(Z_1\) and the interchange of \(Z_1,Z_2\). In terms of the three coordinate functions on the round sphere the generators are given by \(\operatorname{diag}(-1,-1,1)\) and \(\operatorname{diag}(1,-1,-1)\), respectively. As these functions span the first eigenspace and no nonzero linear combination is fixed by both generators, \(1=n/2\) is excluded on invariant functions. We take the following invariant potentials.
\[
 |Z|^2\exp\!\left(\frac t2
        \left(\frac{|Z_1|^2-|Z_2|^2}{|Z_1|^2+|Z_2|^2}\right)^2\right),\qquad |t|\le\tfrac14 .
\]
The exponent is basic. Subtracting the mean \(1/3\) from the squared height multiplies the potential by \(e^{-t/6}\) and leaves the metric unchanged. Substituting
\(\Delta_{\omega_0}=\tfrac12(1+|z|^2)^2\partial_z\partial_{\bar z}\)
in \eqref{eq:basic-path} gives
\[
 \frac{\omega_{0,t}}{\omega_0}
 =1+t\Delta_{\omega_0}\left(\frac{1-|z|^2}{1+|z|^2}\right)^2
 =1+t-3t\left(\frac{1-|z|^2}{1+|z|^2}\right)^2 .
\]
So \(1/2\le1-2|t|\le\omega_{0,t}/\omega_0\le1+2|t|\), and the expansion
of the logarithm in \eqref{eq:cover} gives
\[
 \rho^{D_t}
 =-\mathrm{i}\partial_B\bar\partial_B\left[\log\frac{\omega_{0,t}}{\omega_0}
 +t\left(\frac{1-|z|^2}{1+|z|^2}\right)^2\right]
 =2t\left(1-3\left(\frac{1-|z|^2}{1+|z|^2}\right)^2\right)\omega_0+O(t^2).
\]
For \(|z|=1\) the coefficient of \(t\) does not vanish. Note that the Lee
class is fixed, so by \eqref{eq:powers} the volume is unchanged and the
trace still has integral zero. In transverse complex dimension one,
using \eqref{eq:real}, \eqref{eq:direct} and the second and fourth moments
\(1/3\) and \(1/5\) of the height on the round sphere, we get
\[
 \frac{\mathcal{P}_2(\omega_t)}{4\operatorname{Vol}(g_t)^{2/3}}
 =\frac1{2\operatorname{Vol}(g)}\int_M|\operatorname{Ric}(D_t)|_{g_t}^2\,dV_{g_t}
 =\tfrac{16}5t^2+O(t^3).
\]
The left-hand side is smooth in \(t\), with derivative \(32t/5+O(t^2)\).
As the volume is constant, \(\omega_t\) cannot be critical for
\(\mathcal P_2\) if \(0<|t|\ll1\).

The round eigenvalues are \(\ell(\ell+1)/2\), \(\ell=0,1,\ldots\).
Subtracting \(1/3\) from the square of the height gives an invariant
eigenfunction for \(3\), the first positive eigenvalue on invariant functions.
Now let \(v\) be invariant and basic, with integral zero with respect to
\(dV_{g_t}\). Subtracting its \(g\)-mean can only increase its squared
\(L^2(g_t)\) norm. As \(dV_{g_t}/dV_g=\omega_{0,t}/\omega_0\) by
\eqref{eq:split}, we obtain
\begin{align*}
 \int_M v^2\,dV_{g_t}
 &\le\int_M\left(v-\frac1{\operatorname{Vol}(g)}\int_Mv\,dV_g\right)^2dV_{g_t}
 \le(1+2|t|)\int_M\left(v-\frac1{\operatorname{Vol}(g)}\int_Mv\,dV_g\right)^2dV_g\\
 &\le\frac{1+2|t|}3\int_M|\bar\partial_Bv|_{\omega_0}^2\,dV_g
 =\frac{1+2|t|}3\int_M|\bar\partial_Bv|_{\omega_{0,t}}^2\,dV_{g_t}.
\end{align*}
The inverse metric and volume factors cancel in the last equality.
Thus \(-\Delta_{\omega_{0,t}}\ge2\) on invariant basic functions of \(g_t\)-mean zero. Using the first positive
eigenvalue \(1\) of \(-\Delta_{\omega_0}\) for the round metric in the same argument gives \(-\Delta_{\omega_{0,t}}\ge2/3\)
on all basic functions of \(g_t\)-mean zero. These gaps from \(1\) and \(0\), respectively,
and elliptic estimates give uniform bounds for \(K\) and \(K_\Delta\).
For \(0<|t|\ll1\),
\[
 K_\Delta\left(\frac{\mathcal{P}_2(\omega_t)}{4\operatorname{Vol}(g_t)^{2/3}}\right)^{1/2}
 = K_\Delta\left(\frac4{\sqrt5}|t|+O(t^2)\right)
 \le\frac3{4K(1+4K)} .
\]
Corollary~\ref{cor:surfacesingle} now gives an Einstein--Weyl Vaisman
metric in the same Lee class.

\section*{Declaration on the use of AI}
In May 2026 the authors obtained the critical point characterization
on the space of unit-Lee Vaisman metrics. They subsequently used GPT~6 Astra
to help refine the functional and derive the extensions
\eqref{eq:preferred-functional} and \eqref{eq:class-functional}.
They also used it to check calculations and references, revise the
exposition and proofread the \LaTeX{} source. Each author takes full
responsibility for the entire manuscript.

\end{document}